\documentclass[a4paper]{article}

\usepackage[utf8]{inputenc}
\usepackage[T1]{fontenc}

\makeatletter
\newcommand{\getlabeltitle}[1]{%
  \@ifundefined{r@#1}{}{%
    \unexpanded\expandafter\expandafter\expandafter{%
      \expandafter\expandafter\expandafter\@firstoffive\csname r@#1\endcsname
    }%
  }%
}
\makeatother

\makeatletter
\newcommand{\getlabelanchor}[1]{%
  \@ifundefined{r@#1}{}{%
    \unexpanded\expandafter\expandafter\expandafter{%
      \expandafter\expandafter\expandafter\@fourthoffive\csname r@#1\endcsname
    }%
  }%
}
\makeatother

\usepackage{letltxmacro}

\makeatletter
\AtBeginDocument{%
  \LetLtxMacro{\origeqref}{\eqref}
  \RenewDocumentCommand{\eqref}{s+m}{%
    \IfBooleanTF{#1}{%
      \origeqref*{#2}%
    }{%
      \origeqref{#2}%
    }%
  }
}
\makeatother

\usepackage{microtype}

\usepackage[pass]{geometry}

\usepackage{amssymb}

\usepackage{amsmath}

\usepackage[authoryear]{natbib}

\defcitealias{Brouwer.Papers}{Brouwer Papers}

\usepackage[german,dutch,french,english]{babel}
\usepackage[maxlevel=3]{csquotes}
\usepackage{enumitem}
\usepackage{hyphenat}
\usepackage{graphicx}

\newcommand{\french}[1]{\foreignlanguage{french}{#1}}
\newcommand{\german}[1]{\foreignlanguage{german}{#1}}
\newcommand{\dutch}[1]{\foreignlanguage{dutch}{#1}}
\newcommand{\english}[1]{\foreignlanguage{english}{#1}}

\usepackage{ifthen}
\makeatletter
\newcommand{\amend}[1]{%
\ifthenelse{\equal{\f@shape}{it}}%
{$\langle$\kern-0.5pt#1$\rangle$}%
{$\langle$#1$\rangle$}%
}
\makeatother

\usepackage{hyperref}

\newcounter{qsubequation}
\renewcommand\theqsubequation{\alph{qsubequation}}

\usepackage{marginnote}

\usepackage{enumitem}
\setlist[itemize]{label={-}}

\newlist{eqquote}{itemize}{2}
\makeatletter
\setlist[eqquote]{
first=\item[]\phantomsection\def\@currentlabel{\theequation}{\ifnum\value{qsubequation}<2\stepcounter{equation}\fi}\def\@currentlabel{\theequation\ifnum\value{qsubequation}>0{\theqsubequation}\fi}\marginnote{\hspace{-\marginparsep}\llap{(\@currentlabel)}},
rightmargin=\leftmargin,
parsep=0pt,
listparindent=\parindent
}
\makeatother

\makeatletter
\renewcommand{\eqref}[1]{\textup{\eqreftagform@{\ref{#1}}}}
\let\eqreftagform@\tagform@
\def\tagform@#1{%
 \marginnote{(#1)}%
}
\makeatother

\newcommand{\maineqref}[1]{%
\StrRemoveBraces{\getrefnumber{#1}}[\tmp]%
(\StrGobbleRight{\tmp}{1})%
}

\usepackage{etoolbox}
\makeatletter 
\patchcmd{\@maketitle}{\vskip 2em}{\vskip 0em}{}{}
\makeatother

\title{Second order, second act: Brouwer's articulations of reflexive mathematics}

\author{Mark van Atten\thanks{Archives Husserl, UMR8547 Pays Germaniques  (CNRS\,/\,ENS), 45 rue d'Ulm, 75005 Paris, France.
\url{vanattenmark@gmail.com}}}

\begin{document}

\maketitle

{\hfill\emph{to Carl}}

\vspace{-1em}

\begin{abstract}
In his dissertation
Brouwer introduces a distinction between  
two
\enquote{orders}
of mathematics, 
and in later work between 
two
\enquote{acts} of intuitionism. 
I argue
that the 
(language-independent variety of)
second-order mathematics and the second act
are
different articulations of the same reflexivity.
This reveals a thread in the development of intuitionism, 
along which Brouwer’s emphasis on reflection shifts 
from cautioning against epistemological confusion 
to opening up a new realm of mathematical constructions.
Among the sources used is a hitherto unpublished manuscript 
from around 1946.
From this and further textual considerations, 
I then argue that
Bentzen's interpretation of second-order mathematics 
is incorrect.
\end{abstract}

\setcounter{tocdepth}{2}
\tableofcontents

\restoregeometry

\pagebreak

\section{Introduction}

In Brouwer’s intuitionism, 
a distinction between 
\enquote{first-order} 
and 
\enquote{second-order} 
mathematics
is introduced in his dissertation from 1907,
and then, 
in the Berlin lectures of 1927 and notably in publications after 1945, 
one between 
\enquote{the first act}
and 
\enquote{the second act}
 of intuitionism. 
As both distinctions are operative at the highest level of generality,
it is natural to ask
whether they are related and, if so, how.

The aim of this paper is to answer that question
by tracing,
through both published and unpublished material,
a persistent thread in the development of Brouwer's intuitionism,
starting from his dissertation.
I first verify the textual basis for the claim that
\begin{enumerate}[label=(\roman*)]
\item\label{L137}
second-order mathematics is introduced in two kinds, 
one independent of language and acting on (objectified) mathematical acts, 
and one acting on mathematical language.
\end{enumerate}
This will be of particular relevance to claims
\ref{L138}~and~\ref{L141}.
I argue that
\begin{enumerate}[label=(\roman*), resume]
\item\label{L138}
when second-order mathematics
is limited to the languageless kind,
the two distinctions,
which each articulate a form of reflexivity in mathematics,
actually provide different articulations of 
one and the same reflexivity:
in intuitionism mathematical activity can be studied mathematically,
with mathematical implications.
\end{enumerate}
My argument here is partly based on
a manuscript from around 1946,
hitherto unpublished,
in which Brouwer takes up
the two 
\enquote{orders} 
again.

\begin{enumerate}[label=(\roman*), resume]
\item\label{L139}
Brouwer employs the two articulations 
depending on the function of the writing in which they occur;

\item\label{L140}
Brouwer's use of these articulations over time shows a shift in
the function of his emphasis on reflection:
early on it is to caution against a certain confusion,
later it is to open up a new realm of mathematical constructions.
\end{enumerate}

I had used the understanding of the two orders themselves,
such as it figures in~\ref{L137},
in a paper on induction
\citep{Atten2024}.
That understanding was criticised in \citet{Bentzen2025}.
I here argue,
on the basis of the arguments for claims 
\ref{L137}~and~\ref{L138},
that
\begin{enumerate}[resume*]
\item\label{L141}
Bentzen's interpretation of second-order mathematics,
according to which it is intrinsically language-dependent, 
is incorrect.
\end{enumerate}

Section~\ref{L106} 
presents second-order mathematics
in a verification of
\ref{L137}.
Section~\ref{L112} 
presents the two acts.
Section~\ref{L111} 
argues for points
\ref{L138}~through~\ref{L140}.
Section~\ref{L120}
takes up section~\ref{L106}
again
to identify further implicit
instances of the languageless kind of second-order mathematics
in Brouwer's writing after the dissertation,
instances that exploit a different type of data that reflection can provide.
This enriches observation (iv).
Section~\ref{L103} 
then argues for~\ref{L141}.
An appendix gives the relevant part of that manuscript from around 1946.%
\footnote{%
The Brouwer archive contains his graduate notebooks 
and a set of 22 manuscript pages of an earlier version of the dissertation,
both in the \citetalias[folder 119]{Brouwer.Papers};
respective transcriptions are
\citet{Kuiper2004}
and
\citet[appendix 3]{Stigt1990}.
They contain some material that is,
to varying extent, 
informative about the genesis of the particular passages
in the dissertation that will be discussed below.
But to concentrate on my argument,
which will be developed forward from the dissertation in its final version,
I will not elaborate on that earlier material here.}

\section{The two orders}%
\label{L106}

\subsection{The introduction of the orders in the dissertation}%
\label{L124}

We will see that in his dissertation,
Brouwer defines second-order mathematics 
(and,
implicitly,
first-order mathematics)
by characterising it as an instance of
\enquote{\dutch{wiskundig bekijken}},
a term best translated as
\enquote{mathematical viewing},
although one also sees
\enquote{mathematical consideration}.%
\footnote{Notably the
\emph{Collected Works}
use the latter,
and I quoted that without further ado
in \citet{Atten2024}.
I now have a preference for
\enquote{viewing}.
To me,
the difference lies not so much
in their ranges of meaning
(in this context),
as in some primary connotations:
the intuitive versus the conceptual; seeing versus thinking.}
This is an act that he first introduces in connection with our
qualitative experience of nature:
\begin{quote}
Man has a faculty which accompanies 
all his interactions with Nature, 
a faculty of viewing his life mathematically, 
seeing in the world repetitions of sequences, 
causal systems in time. 
The fundamental phenomenon here is no more 
than the intuition of time, 
which makes repetition of 
\enquote{thing-in-time-and-again-thing} 
possible and on the basis of which moments of life fall apart 
as sequences of qualitatively different things;%
\footnote{Translator Van Stigt comments:
\enquote{%
The translation of the 
\emph{Collected Works} 
omits the word 
\enquote{and} 
(Du[tch] 
\enquote{en op grond waarvan \dots}%
), 
giving the wrong interpretation that 
\enquote{moments of life break up} 
as a consequence of 
\enquote{repetition in the form of thing and again thing}; 
in the original version this clause depends directly on 
\enquote{the intuition of time}%
} 
\citep[p.~149n]{Stigt1990}.} 
these are subsequently
concentrated in the intellect as mathematical sequences, 
not sensed but perceived.%
\footnote{%
\,\enquote{Not sensed but perceived}:
in Dutch,
\enquote{\dutch{niet gevoelde, doch waargenomen}}.
Among the uses of the verb
\enquote{\dutch{waarnemen}}
listed in the dictionary
\emph{\dutch{Woordenboek der Nederlandsche Taal}},
the relevant one here is
\enquote{in applications where the visual aspect of perception has been pushed
into the background or has even disappeared entirely, 
and where either
the notion of sensation in a broader sense 
or in a purely mental sense
is dominant}
(trl.~MvA).
This corresponds to one of 
the meanings of
\enquote{perception}
given in the 
\emph{OED}: 
\enquote{The
taking cognizance or being aware of objects in general; sometimes
practically = consciousness}.
} 
\citetext{\citealp[p.~81]{Brouwer1907}, trl.~\citealp[pp.~148–149]{Stigt1990}}
\end{quote}
Without going into details,
we note that this viewing provides the basis
for the observation of regularities
and for 
(rightly or wrongly)
coming to see one experience as an intermediate goal towards another,
hence the term
\enquote{causal sequences}.%
\footnote{These are discussed in 
\citet{Brouwer1907, Brouwer1929A, Brouwer1933A2,Brouwer1949C}.}
Pure mathematics 
can be applied to extend the scope of such sequences:
\begin{quote}
This intellectual manner of looking at the world expands, because man builds up 
pure mathematics out of the basic intuition of the intellect, without reference to 
immediate applicability, and thus obtains a ready supply of unreal causal sequences 
which only wait for an opportunity to be projected into reality.
\citetext{\citealp[pp.~82–83]{Brouwer1907}, trl.~\citeyear[p.~53]{Brouwer1975}}
\end{quote}

Finally,
Brouwer notes the inclusion, 
in the domain of mathematical viewing,
of the inner realm of
intuitive mathematics.%
\footnote{In a higher sense which is determined by his ethical and mystical views,
Brouwer rejected that inward turn of mathematical viewing,
but that is also the sense in which he rejected practicing mathematics at all;
a characteristic assertion of his is that
\enquote{%
In religious truth, 
in wisdom, 
which suspends the splitting into subject and something separate, 
there is no mathematical intellection, 
as the appearance of time is no longer
accepted}
\citetext{\citealp[p.~154]{Brouwer1908c}, trl.~\citealp[p.~40]{Atten.Sundholm2017}}.
It is this view that explains contemporaneous private notes such as
\enquote{One’s aim in life could be the abolition of and the deliverance from all
mathematics}
and
\enquote{Mathematics and its application are sinful because of the intuition of
time which is directly experienced as sinful}
\citep[pp.~399, 400]{Stigt1990}.
For a discussion of Brouwer's curious pairing
of writing such remarks and writing a dissertation in mathematics,
see
\citet[pp.~78–81]{Dalen2013}.
\emph{Within}
the foundations of mathematics,
such as Brouwer develops the subject in his dissertation,
he accepted this inward turn.}
He does so
in a long footnote,
returns to the subject in a shorter footnote,
and applies it
in the main text at the end,
in a hierarchy erected in a discussion of (mainly) 
Hilbert's early program.
In mathematical viewing of mathematics,
the relations between early and later elements in a causal sequence
can take on mathematical necessity,
and repetition of acts and objects that of principled iterability.
We will see Brouwer's examples of it below
in section~\ref{L125},
together with the second footnote;
examples of reconstructed applications 
in section~\ref{L120};
and discussion of the hierarchy in section~\ref{L108}.

Here I discuss 
the first footnote,
since it contains Brouwer’s most explicit general characterisation of 
the second order.
The footnote is added to the remark
that
\enquote{apart from 
experimental science, 
no other science exists barring only the properties of intuitive mathematics}
\citetext{\citealp[p.~98]{Brouwer1907}, trl.~\citeyear[p.~61]{Brouwer1975}}
and 
aims
to make it more precise 
(\enquote{Strictly speaking, \dots}).
In the original,
it reads
as follows:
\begin{eqquote}\label{L126}%
\dutch{Eigenlijk
is het gebouw der intuitieve wiskunde zonder meer
een 
\emph{daad}, 
en geen \emph{wetenschap}; 
een wetenschap, 
d.w.z.~een samenvatting van in den tijd herhaalbare causale volgreeksen, 
wordt zij
eerst in de wiskunde der tweede orde, die het \emph{wiskundig bekijken
van de wiskunde} of \emph{van de taal der wiskunde} is: 
eerst daar bestaat causaal verband in de wijze van opvolging der wiskundige
systemen
eenerzijds,
en
der wiskundige teekens, woorden of begrippen andererzijds; maar daar, evenals bij de theoretische logica,
hebben we ook weer te doen met een \emph{toepassing der wiskunde},
met een
\emph{ervaringswetenschap}. 
Men vergelijke in dit verband de
ontwikkelingen van het derde hoofdstuk.}
\citep[p.~98n1, original emphasis]{Brouwer1907}
\end{eqquote}
The translation in the \emph{Collected Works} reads:
\begin{eqquote}\label{L135}%
Strictly speaking the construction of intuitive mathematics 
in itself is an \emph{action} 
and not a \emph{science};
it only becomes a science,
i.e.~a totality 
of causal sequences,
repeatable in time,
in a mathematics of the second order,
which consists of
\emph{the mathematical consideration of mathematics}
or \emph{of the language of mathematics};
only there one meets with causal connections in the way in 
which mathematical systems on the one hand, 
mathematical symbols, words or ideas on the other 
hand, succeed one another. 
But there, 
as in the case of theoretical logic, 
we are concerned with an 
\emph{application of mathematics}, 
that is with an \emph{experimental science}. Cf.~in this connection the 
developments of the third chapter. 
\citep[p.~61n1, original emphasis]{Brouwer1975}
\end{eqquote}

To clarify the philosophical meaning
of the footnote,
we will compare this translation with that by
Van Stigt.
My view will be that
on the philosophical point relevant here,
the translation in the
\emph{Collected Works},
while correct,
conveys the meaning of the original less clearly.
The detailed look we have to take at the grammar in Brouwer's passage
will be important also to the philosophical ends
of sections
\ref{L111}~and~\ref{L103}.

Van Stigt
(who, for his purpose, has no need for its first and last sentences)
translates:
\begin{eqquote}\label{L133}%
Mathematics becomes a science, i.e.~a linking-together of sequences repeatable in time, 
causal sequences, in the domain of second-order mathematics,
which is \emph{mathematical viewing of mathematics} and of{\kern 1pt}%
\footnote{[It would correspond more closely to~\eqref{L126}
to put this
\enquote{of},
too,
in italics.]} 
\emph{the language of mathematics}, 
causal coherence in the first instance exists in the way mathematical
systems succeed one another, in the second instance in the way 
mathematical symbols, words or notions succeed each other. But this, like theoretical
logic, is an application of mathematics, an experimental science. 
\citep[pp.~186–187, original emphasis]{Stigt1990}
\end{eqquote}

In comparing these two translations,
we will concentrate on the phrase
\begin{eqquote}\label{L118}%
\dutch{daar bestaat causaal verband in de wijze van opvolging der wiskundige
systemen
eenerzijds,
en
der wiskundige teekens, woorden of begrippen andererzijds}.
\end{eqquote}
The combination
\enquote{\dutch{verband in}}  is used to indicate  
the existence of relations, of structure, or coherence, 
\emph{within}
a single domain or object.
For contrast (here and in section~\ref{L103}):
to indicate the existence of relations, of structure, or coherence
\emph{between} 
two domains or objects,
one uses not the preposition 
\enquote{\dutch{in}}
but
\enquote{\dutch{tussen}}.
The prepositions 
\enquote{\dutch{in}} and 
\enquote{\dutch{tussen}} 
differ in that the former has internal, 
the latter external relational scope. 

Brouwer 
combines
\enquote{\dutch{verband in}} 
with the singular 
\enquote{\dutch{de wijze van opvolging}} (the way of succession).%
\footnote{It is possible to combine
\enquote{\dutch{verband in}}
with a plural term,
which is then understood to refer to a plurality that is in a relevant sense homogeneous.
For example,
\enquote{\dutch{Er zit verband in die beweringen}},
means
that certain claims are coherent, or connected.}
That complement is then specified into two cases
by means of
\enquote{eenerzijds \dots{} andererzijds}
(on one side \dots{} on the other side).
The second case is stated elliptically:
\enquote{\dutch{de wijze van opvolging}} 
is not repeated, 
but implied by the genitive \enquote{\dutch{der wiskundige teekens, woorden of begrippen}}.
Thus,
the phrase attributes causal structure within each of two objects:
the first is the way in which mathematical systems succeed one another,
the second the way in which  mathematical signs, words or concepts succeed one another.
For clarity and for reference in section~\ref{L115},
we note that the form of the phrase is
\begin{eqquote}\label{L100}%
there is a causal structure in A on the one hand, and in B on the other hand.
\end{eqquote}

Both translations express this, 
but Van Stigt is clearer.
He chooses to translate
\enquote{\dutch{eenerzijds \dots{} andererzijds}}
not literally
in terms of
\enquote{sides} 
or,
as in the \emph{Collected Works}, 
of \enquote{hands},
but of
\enquote{instances}.
\enquote{Instances} is
more specific than the other two,
in a way that 
helps bring out the fact that the preposition being translated is
\enquote{\dutch{in}}
and not
\enquote{tussen}.
This also discourages an 
association of 
\enquote{the one hand} and 
\enquote{the other hand}  
with two objects 
(each of which may be a collection)
between which causal connections are said to obtain;
while grammatically incorrect,
some readers may at first read it that way.
Finally,
Van Stigt chooses
to engage in 
a minor structural modification by repeating the verb
\enquote{succeed}.
This has the same function:
to bring out that Brouwer is in effect making
two remarks of the same form 
about two separate successions.
Thereby his translation is more explicit 
about the grammatical structure of Brouwer’s remark below its surface.

Of course,
if the 
translation of~\eqref{L118}
in the
\emph{Collected Works}
at the indicated points stays
closer to Brouwer's original wording
than Van Stigt's,
then my preference for the latter
also entails the view 
that that wording itself
could have been
clearer.
But ambiguous,
and in particular:
ambiguous between 
an
interpretation
that Van Stigt's translation captures 
and 
one that it misses,
it is not.

The grammatical structure of Brouwer's sentence mirrors the distinction 
in the forms that second-order viewing can take,
as he characterises second-order mathematics here precisely in terms of 
these ways of succession.
In turn,
this confirms that the preceding disjunction in
\enquote{\dutch{het wiskundig bekijken van de wiskunde of van de taal der wiskunde}}
is 
classificatory or taxonomic,
as it is this that the 
\enquote{eenerzijds \dots{} andererzijds}
refers back to.
The fact that it is a taxonomy that is being described here also explains
why Van Stigt 
can choose
to translate the disjunctive 
\enquote{of van} 
in
Brouwer's Dutch by
the conjunctive
\enquote{and of}:
each instance of the concept 
\enquote{second-order mathematics}
is of the one kind \emph{or} of the other,
and
under that concept fall instances of the one kind \emph{and} of the other.
Brouwer in his wording takes the first perspective,
Van Stigt the second.
Since unlike the case just discussed
there is no particular advantage to Van Stigt's choice to diverge,
on this point the translation in the \emph{Collected Works}
is preferable.

Brouwer does not state what first-order mathematics is,
but implies that it is mathematics 
that does not involve the mathematical viewing of either of the two kinds 
that define second-order mathematics.

Depending on both forms of second-order mathematics
is a well-known general view that Brouwer
held in his dissertation and his whole career
on the relation of mathematics to language.
First of all,
the latter is an  
optional 
\emph{accompaniment}.
To give just two examples from the dissertation:
\begin{quote}
On the basis of linguistic images which accompany basic mathematical truths 
in actual mathematical structures, 
it is sometimes possible to build up linguistic 
structures, sequences of sentences, proceeding according to the logical laws. 
If 
it turns out that such a structure can never produce 
the linguistic form of a contradiction, 
then all the same it belongs to mathematics only in its quality of a linguistic structure, 
and it has nothing to do with mathematics outside of it, 
such as ordinary arithmetic or geometry. 
\citetext{\citealp[p.~132]{Brouwer1907}, trl.~\citeyear[p.~75]{Brouwer1975}}
\end{quote}
and
\begin{quote}
language, 
which is a means, however imperfect, for the communication of mathematics, but 
which has nothing to do with mathematics as such, except as an accompaniment
\citetext{\citealp[pp.~140–141]{Brouwer1907}, trl.~\citeyear[p.~79]{Brouwer1975}}
\end{quote}
And while in practice language may serve to draw our attention to certain 
mathematical constructions in the mind,
the latter could always have been made without depending on it:
\begin{quote}\label{L110}
So the idea that by means of such linguistic structures we can obtain knowledge 
of mathematics apart from that which can be constructed by 
\emph{direct} 
intuition, is 
mistaken.
\citetext{\citealp[p.~132]{Brouwer1907}, trl.~\citeyear[p.~75]{Brouwer1975}}
\end{quote}
But the accompaniment is,
for all that,
\emph{systematic}.
The act itself of seeing linguistic constructions 
\emph{as} 
accompaniment
of mathematical ones
combines 
(1) prior
second-order mathematics acting on 
mathematical constructions
and 
(2) prior
second-order mathematics acting on 
mathematical language,
which enabled one to see 
the structure in each.
(The subsequent seeing of 
a correspondence between the
structures obtained
is not itself a variety of
second-order mathematics:
it is an act of (applied) first-order mathematics.)

At the end of this footnote,
Brouwer 
gives a general reference to chapter 3 of his dissertation
(\enquote{Mathematics and logic}).
I will come back to that in section~\ref{L115}.

\subsection{The examples of second-order mathematics in the dissertation}%
\label{L125}

Having thus defined second-order mathematics,
Brouwer gives the first examples of judgements based on it on page 119:
\begin{eqquote}\label{L101}%
\begin{enumerate}
\item the very possibility of mathematical synthesis,
of thinking many-one-ness, and of the repetition thereof
in a new many-one-ness.
\item the possibility of intercalation 
(namely that one can consider as a new element
not only the totality of two already compounded,
but also that which binds them:
that which is not the totality and not the element)
\item the possibility of infinite continuation 
(axiom of complete induction)
\end{enumerate} 
\citetext{\citealp[pp.~119–120]{Brouwer1907}, trl.~\citeyear[p.~70]{Brouwer1975}}
\end{eqquote}
These judgements,
he adds,
\enquote{\dutch{are read off as mathematical possibilities of building 
on the ground of
the basic intuition of time or many-oneness}}.%
\footnote{\label{L132}%
In the original,
\enquote{\dutch{worden afgelezen als wiskundige
bouw-mogelijkheden op grond van de oer-intuitie van
tijd of van veeleenigheid}}.
Here \enquote{\dutch{aflezen}}, to read off, is 
translated in the
\emph{Collected Works}
with the bland
\enquote{obtain},
which is unsuggestive about the means used
(and thereby less resistant to misinterpretation).
Be that as it may,
the English
\enquote{read off}
allows just as much
for the figurative sense of 
\enquote{\dutch{lezen}}
involved;
in the 
\emph{OED}'s 
terms,
of noting in definite form,
as the result of inspection.
Language in this case comes in in the expression,
but not in the content.
On this use of
\enquote{read off},
see also section~\ref{L128}.}
Note that what 
Brouwer here classifies 
as second-order are the judgements that these possibilities exist,
that is,
that it is an a priori truth that the mind can carry out the described acts;
he is not classifying individual performances of those acts
as belonging to second-order mathematics.
Mathematical viewing of mathematics is,
to borrow a distinction from Gödel,
not concerned with
factual self-knowledge,
but with essential self-knowledge.%
\footnote{(Draft) letter to Paul Tillich, quoted in \citet[p.~259]{Atten2006b}.}

That these three judgements are,
indeed,
examples of second-order mathematics
is made clear in the footnote that Brouwer adds.
It contains a warning and an explanation:
\begin{eqquote}\label{L104}%
One must however not try to base mathematics or experience on these judgments: 
the latter 
are the result of the 
\emph{mathematical contemplation} 
of the basic intuition 
and hence presuppose the 
basic intuition in the contemplation as well as in that which is contemplated; 
they belong to what 
we shall call in the next chapter 
\emph{mathematics of the second order}. 
\citetext{\citealp[p.~119]{Brouwer1907}, trl.~\citeyear[p.~70]{Brouwer1975},
original emphasis}
\end{eqquote}
Brouwer here seems
wholly unaware that  he had already introduced
mathematics of the second order
in the footnote on page 98,
by that term and with a full explanation of its meaning.
This stands as a remarkable fact.
As for an explanation,
one hypothesis is that the footnote on page 119 was actually written before that on page 98;
that the latter contains or subsumes remarks that Brouwer initially intended to include in chapter 3;
and that
when coming to write the footnote on page 98,
Brouwer forgot to adjust the phrase
\enquote{what we shall call in the next chapter} 
in the footnote on page 119.%
\footnote{%
\label{L127}%
Relevant to this hypothesis are a general and a specific fact
about the process of writing and printing the dissertation.
(For the dates and letters,
see 
\citet{Dalen2011}
and its online supplement.)

The general fact is that
Brouwer was in a hurry throughout the actual writing of his manuscript,
as his grant would run out by mid-November 1906:
\enquote{Considering that in September
1906 Brouwer had not put any part of the dissertation worth mentioning on paper,
and that in October he was still arranging the material, 
when he had already told
the publisher to start printing, 
it is a small miracle that he eventually finished in
February 1907} \citep[p.~86]{Dalen2013}.
That last month is a reference to the thesis
defence on the 19th.
By November 11, 1906, Korteweg had read a draft of chapter 3,
but that was also the day he insisted on the deletion
of 
certain specific
parts of chapter 2.
Actual printing had begun by December 8
(after a brief conflict with his publisher);
page proofs were discussed in January,
and on January 23 Brouwer writes to Korteweg that
\enquote{in order to lose no more time,
I will,
with your permission,
make no more changes in the text}
\citep[p.~37]{Dalen2011}.

The specific fact concerns not 
the writing of the manuscript, 
but the proofreading phase.
The printer produced
sheets containing 16 pages at a time,
and sent each sheet
to Brouwer for correction when ready,
sometimes in several rounds.
Besides the back-and-forth of sheets
between Brouwer and the printer,
they were also sent back and forth between 
Brouwer and Korteweg 
(see the letters from Brouwer of January 18 and 21, 1907).
In the final printing of \citet{Brouwer1907},
before cutting,
the footnote on p.~98 
appeared on the second page on sheet 7,
but the one on p.~119
on the seventh page on sheet 8.
(The first page on each sheet marks the number of the latter,
visible from page 17 on.)
Since they are thereby 119-98=21 pages apart,
more than the 16 pages on a sheet,
and 
assuming that during the printing process as a whole
this number of 21 was not reached by inserting 6 or more new pages
(of which the correspondence gives no indication),
the notes were 
on separate sheets throughout.
That adds 
to the plausibility of Brouwer,
in the rushed back-and-forths, 
losing sight of the connection between the two footnotes.}

The three example judgements Brouwer gives 
in~\eqref{L101}
are 
purely mathematical in nature,
which is why
this footnote to them identifies the second order mathematics involved
in terms of the basic intuition,
without bringing in language.%
\footnote{%
On this point also 
\citet[pp.~375–376]{Brouwer1928A2}.
Van Stigt 
\citeyearpar[p.~161]{Stigt1990}
comments on the second footnote:
\enquote{%
This demarcation between 
\enquote{pure-mathematical activity} 
and 
meta-mathematical consideration 
of its properties applies a-fortiori to any 
consideration of mathematical activity as expressed in symbols}.
Note that this comment also shows that for Van Stigt
the
\enquote{meta-mathematical}
is not limited 
to metamathematics in Hilbert's sense.}

The final example of second-order mathematics
to be found in the dissertation
occurs in
chapter 3,
where it finds application 
in a hierarchy of certain phases (\emph{\dutch{phasen}}) or stages.
The 
title that Brouwer gives 
to this hierarchy is
\enquote{Enumeration of the phases which are confused in the logical treatment of mathematics}.
That announces a rather limited range.%
\footnote{\label{L122}%
Bentzen writes: 
\enquote{Recall
that this hierarchy describes the process of repeatedly making the unjustified
transition from the original mathematics of first order to other domains through
linguistic means} 
\citep[p.~76]{Bentzen2025}. 
However,
the hierarchy itself describes nothing untoward.
What is unjustified are not the transitions themselves, 
but the ascription of a certain role to later phases with respect to earlier ones
\citetext{\citealp[pp.~165, 172, 175]{Brouwer1907}, trl.~\citeyear[pp.~90, 94, 95]{Brouwer1975}}.
This distinction of correct and incorrect uses of the hierarchy
is also an ingredient of Brouwer's judgement,
in the 1920s, 
that
success will come for Hilbert's (later) program but will be of little value 
\citep[p.~3]{Brouwer1924N}.}
In fact,
the primary aim of the formulation of the hierarchy 
is to allow a detailed
analysis of Hilbert's (in effect: early) program for a formal consistency proof.
When introducing the section in which the hierarchy occurs,
a few pages earlier,
Brouwer commented on that program as follows:
\begin{eqquote}\label{L143}%
Evidently this can only be attained by considering the very signs which express 
the axioms as a mathematical system, by formulating the principles of logic, in 
the manner of the algebra of logic, as rules allowing to extend this system, and by 
proving mathematically that these rules taken from the algebra of logic can never 
lead to an equation together with its negation.
\citetext{\citealp[p.~170]{Brouwer1907}, trl.~\citeyear[p.~93]{Brouwer1975}}
\end{eqquote}
The hierarchy is drawn up to consider
this attempt in some detail.
Here are its first four phases,
which,
out of the eight that Brouwer gives,%
\footnote{He indicates that it could be continued (indefinitely).}
are the ones most relevant to the present discussion:
\begin{eqquote}\label{L136}%
\begin{enumerate}

\item The pure construction of intuitive mathematical systems which, if  they are applied, are turned outward in life by taking a mathematical view of the world.

\item The linguistic parallel to mathematics: mathematical speaking or writing.

\item The mathematical study of language:
we notice logical linguistic structures, 
raised according to principles from ordinary logic or from its extension by the logic of relations, i.e.~logistics, but the elements of these linguistic structures accompany 
mathematical structures or relations.

\item 
No longer thinking of a meaning%
\footnote{[The \emph{Collected Works} have \enquote{Forgetting the sense}.
\enquote{Forgetting} for
\enquote{\dutch{het niet meer denken aan}}
is less precise, 
and instead of
\enquote{sense}
I prefer
\enquote{meaning} 
for
\enquote{\dutch{beteekenis}}.]}
of the elements of the logical figures mentioned just now, 
and imitating the construction of these figures by a new mathematical system of 
the
\emph{second} 
order,%
\footnote{\label{L134}%
[The 
\emph{Collected Works}
omit Brouwer's article,
putting
\enquote{of second order}
for
\enquote{\dutch{der tweede orde}}.
While I do not want to conclude much from that,
I do want to make the conditional observation
that if Brouwer in writing this had the definition in the first footnote in mind,
including the definite article here is somewhat more natural than not including it.]} 
provisionally without a language parallel to the construction; 
this is the system of the logisticians which, 
if it is in the least generalized by a free extension, 
is very well pervious to contradiction,%
\footnote{This omits translating 
\enquote{\dutch{de figuur der}}:
\emph{the figure of} contradiction.} 
unless {Hilbert}'s precautions are taken; 
these precautions form the main content of {Hilbert}'s paper.
\citetext{\citealp[p.~173]{Brouwer1907}, trl.~\citeyear[p.~94]{Brouwer1975}}
\end{enumerate}
\end{eqquote}
The
\enquote{new mathematical system of the \emph{second} order}
is a mathematical system in the sense of~\eqref{L143},
and thereby an example of the other kind of second-order mathematics,
the one viewing mathematical language,
language-dependent by definition.
At the beginning of phase 5,
Brouwer therefore refers to phase 4
as that of
\enquote{het logistisch bouwen},
logistic building.%
\footnote{\label{L131}%
The
\emph{Collected Works}
translate
\enquote{the logical construction}.
Whether
the nominalised infinitive
\enquote{het bouwen}
is best translated
\enquote{the construction}
is a subtle matter.
More importantly,
for Brouwer,
\emph{logistics} 
is concerned with all mathematical language,
not just the part of 
(traditional) 
\emph{logic} 
\citetext{\citealp[p.~129]{Brouwer1907}, trl.~\citeyear[p.~74]{Brouwer1975}}.
This seems to be
just a translator's slip,
given that earlier in the relevant sentence
\enquote{\dutch{logistiek}}
is correctly rendered
\enquote{logistics}.
(Van Dalen in his biography
\citeyearpar[p.~107]{Dalen2013} 
translates more carefully here.)
Perhaps,
by parity of reasoning,
Brouwer 
should 
in the title of the hierarchy
have likewise spoken of
\enquote{the logistic treatment of mathematics}
rather than of
\enquote{the logical treatment};
on the other hand, 
in the result of the logistic treatment one
considers mathematics to be a matter of applying 
(formal) 
logic
to 
(formal)
axioms
\citetext{\citealp[p.~165]{Brouwer1907}, trl.~\citeyear[p.~90]{Brouwer1975}}.}
But,
Brouwer comments further on,
while this treatment of linguistic elements is a variety of
\emph{building},
it is
a different subject than \enquote{mathematics proper}:
\begin{quote}
But the mistake of logistics lies in the fact that it creates nothing else than a 
linguistic structure, which can never be transformed into mathematics proper.
\citetext{\citealp[p.~176]{Brouwer1907}, trl.~\citeyear[p.~96]{Brouwer1975}}
\end{quote}
And Hilbert,
whose program goes further,
is taken to ask for trying
\enquote{to reason from the linguistic system 
to the primary intuition which it accompanies}
\citetext{\citealp[p.~176n1]{Brouwer1907}, trl.~\citeyear[p.~96]{Brouwer1975}}.

We see that, 
in all the examples in the dissertation, 
the distinction between the orders serves, 
beyond its intrinsic epistemological significance, 
to caution against epistemological mistakes.

I close this section with noting an easily navigated ambiguity.
In the context of the linguistic variety of second-order mathematics,
all intuitive mathematics
(phase 1 in the hierarchy)
is of first order.
But in the context of exclusively intuitive mathematics itself,
some of it is of the first order,
and some of the second:
the languageless variety,
which consists in
intuitive mathematics viewing itself.

\section{The two acts}%
\label{L112}

Brouwer's distinction between 
the first and the second act of intuitionism is perhaps best known from
his late English papers
\citeyearpar{Brouwer1952B} 
and
\citeyearpar{Brouwer1954A}, 
and the 
\emph{Cambridge Lectures}
given in the years 1947–1951 
\citep{Brouwer1981A}.  
Here is one such passage,
omitting detailed specifications that 
are not needed
for the present purpose:
\begin{eqquote}\label{L113}%
In this situation intuitionism intervened with two acts, of which the first seems necessarily to lead to destructive and sterilizing consequences; then, however, the second yields ample possibilities for recovery and new developments. To begin with, the
\emph{first  act   of  intuitionism}
completely     separates     mathematics     from mathematical   language,   in particular from
the phenomena of language which are described by theoretical logic, and recognizes that intuitionist mathematics is an essentially languageless activity of the mind having its origin in the perception of {a move of} {time}, i.e.\ of the falling apart of a life moment into two distinct things, one of which gives way to the other, but is retained by memory. If the two-ity thus born is divested of all quality, there remains the {empty form of the} {common substratum of all two-ities}. It is this common substratum, this empty form, which is the {basic intuition of mathematics.}
How much of 
\enquote{separable} 
mathematics 
can be rebuilt in a slightly modified form, 
by unlimited self-unfolding of the basic 
intuition, is introspectively realized. 

\textelp{}

the
\emph{second  act  of intuitionism}
\textelp{}
recognizes the possibility of generating new mathematical entities:

firstly in the form of {infinitely proceeding sequences} $p_1, p_2, \dots$, whose terms are {chosen more or less freely from mathematical} {entities previously acquired}; 
\textelp{}

secondly in the form of mathematical {species}, i.e.\ {properties} supposable for mathematical entities previously acquired
\textelp{}; 
mathematical entities previously acquired for which the property holds are called {elements} of the species.
\citep[pp.~140, 142]{Brouwer1952B}
\end{eqquote}

The two acts
first appeared
exactly 20 years after the dissertation, 
as the
\enquote{Erste} and \enquote{Zweite Handlung des Intuitionismus}
in the Berlin lectures of 1927,%
\footnote{The prior Dutch manuscript \citepalias[folder 165, pp.~4, 7]{Brouwer.Papers} 
has,
correspondingly,
\enquote{\dutch{eerste handeling}}, \enquote{\dutch{tweede handeling}}.}
which appeared only posthumously with \citet{Brouwer1992}.
However,
the two published lectures in the wake of Berlin,
\enquote{\german{Mathematik, Wissenschaft und Sprache}} 
from 1929,
and
\enquote{Willen, weten, spreken}
from 1933,%
\footnote{With respect to their content,
they do occur 
in the Groningen lecture series for mathematicians in 1933,
but go unnamed.
They occur named in the Geneva lectures of November 1933 and March 1934,
where 
on page 1 of the first preserved lecture, 
that of March 7, 1934,
Brouwer refers to
 \enquote{\french{une précédente conférence}}
for
\enquote{le premier acte}
and
\enquote{le second acte}
\citepalias[folder 175]{Brouwer.Papers}.
However,
the texts of the earlier lectures
seem to have been lost.}
for all their generality,
do not contain them.
In fact,
the passage quoted in~\eqref{L113} from 1952
marks their first appearance in print.

Towards an explanation,
note that the
\enquote{Handlungen} in 1927,
and later the \enquote{acts},
are presented as
\emph{interventions}
in the historical development of mathematics:
\enquote{\german{In dieser Sachlage hat der Intuitionismus durch zwei Handlungen eingegriffen}}
\citep[p.~21]{Brouwer1992},
and as we just saw
in~\eqref{L113},
\enquote{In this situation intuitionism intervened with two acts};
similarly
\citet[p.~2]{Brouwer1954A}
and
\citet[p.~4]{Brouwer1981A}.
But neither 
\enquote{\german{Mathematik, Wissenschaft und Sprache}} 
nor
\enquote{Willen, weten, spreken}
is framed as a historical comparison.
The second Vienna lecture,
\enquote{\german{Die Struktur des Kontinuums}},
is,
but only regarding specific views on the continuum;
and while language-independence and the definition of the spread
play a central role in it,
these are presented without further ado.

Also,
the fact that interventions are acts makes the latter term
preferable to 
\enquote{principles},
which Brouwer used 
for the same distinction once,
also at the time of (preparing the) Berlin lectures.%
\footnote{Fraenkel's preface is signed 
\enquote{Ende Dezember 1926}, 
but Brouwer had obtained permission from Teubner for further changes 
(by Fraenkel) 
by the end of January
\citep[online supplement, p.~1434]{Dalen2011}.}
The passage in question occurred in a manuscript 
meant for submission to the
\emph{\french{Revue de métaphysique et de morale}},
which in the end was not published and seems not to have
survived 
\citep[online supplement, p.~1436n4]{Dalen2011}.
However,
Brouwer also contributed it,
in German translation, 
to Fraenkel's book
\emph{\german{Zehn Vorlesungen}},%
\footnote{See Brouwer's letter to Fraenkel of January 28, 1927
\citep[online supplement, pp.~1434–1435]{Dalen2011}.}
where it appears as follows:
\begin{quote}
\german{Nach einer 
(noch nicht veröffentlichten)
Formulierung Brouwers beruht dieser 
\enquote{Neo-Intuitionismus}
auf den folgenden zwei Prinzipien: 
1.~\emph{Prinzip 
der Unabhängigkeit der Mathematik von der mathematischen Sprache.} 
Folgen davon sind in erster Linie die Unabhängigkeit 
der Mathematik von der sprachlichen Erscheinung der sogenannten Logik; 
in zweiter Linie die Unerlaubtheit der Anwendung des Satzes 
vom ausgeschlossenen Dritten in der mathematischen Sprache, 
wenn diese ihre Aufgabe als Instrument zur Festhaltung und 
Übertragung mathematischer Gedanken einigermaßen zu erfüllen 
imstande sein soll. (Zu diesem Verbot des Satzes 
vom ausgeschlossenen Dritten vergleiche man die merkwürdige Parallele, die 
Rudolf Otto in seiner 
\enquote{West-östlichen Mystik} 
(Gotha 1926), 
S.~59f.\ und 374, herausarbeitet.)%
\footnote{[From the suggestions that Brouwer made to Fraenkel 
on how to integrate the passage in the manuscript he had seen,
it is clear that this parenthetical reference to Otto
is Fraenkel's.
On Otto in a Brouwerian context, see \citet[p.~43]{Pambuccian2020}.]} 
2.~\emph{Prinzip der konstruktiven 
Mengendefinition als Ausgangspunkt für die Mathematik.} 
Dieser 
Ausgangspunkt schafft unmittelbar auch nichtabzählbare Mächtigkeiten 
und erlaubt den 
(im alten Intuitionismus unmöglichen) 
Aufbau einer vollständigen Mengenlehre und Analysis 
ohne Verwendung des Satzes vom ausgeschlossenen Dritten, 
also insbesondere 
auch ohne Verwendung des Bolzano-Weierstrassschen Satzes.}
\citep[p.~35, original emphasis]{Fraenkel1927}
\end{quote}
(Note the mentioning of spreads
(\enquote{\german{Mengen}})
but not of the general notion of species.)
As we have seen above,
Brouwer did not retain the term 
\enquote{principle}.

The function of the second act
is to open up an ontological field.
Note that Brouwer's introduction of the objects
mentioned in his formulations of that act
all preceded his explicit isolation of it.%
\footnote{Choice sequences first appeared as intuitionistic objects in print in 
\citet{Brouwer1914},
spreads and species in \citet{Brouwer1918B}.}
That isolation became possible by identifying
a common property of these introductions;
this is what I will turn to now.

\section{The orders and acts as alternative articulations}%
\label{L111}

Here I argue that the distinctions discussed
in the previous two sections
are,
in fact,
the same:
more precisely,
that the 
distinction between 
mathematics of the first order
and the
language\hyp{}independent kind of second-order mathematics
is at root the same as that between
the mathematics 
obtained in the first act
and in the second act.
They are
different articulations of one underlying reflexivity,
presenting it from different perspectives.

This is also the sense in which the distinction of the two orders
subsumes that of the two acts:
there is also the language-dependent variety of second-order mathematics,
but the second act corresponds to the language\hyp{}independent variety.

The argument takes the form of presenting
independent
corroboration
by a manuscript in the Brouwer Papers
numbered 
BMS115,
and likely to have been written 
in 1946 or early 1947.
I refer to 
the appendix of the present paper 
for a transcription of the relevant part
and considerations about the date.
The key passage here is:
\begin{quote}
\dutch{%
[\S11] De wisk\amend{unde} der 2\textsuperscript{e} orde
(met de ongebonden oneindig voortloopende reeks en de spreiding als vruchtbare specialiseering)
mag rijpen
in een willek\amend{eurig}  stadium der wisk\amend{unde} der 1\textsuperscript{e} orde,
hetzij dit stadium het soortbegrip,
en dan tevens het begrip van soort der n\textsuperscript{de} orde,
includeert of niet
(in de oude redactie in 
\german{Math\amend{ematische} Ann\amend{alen}}
is klaarblijkelijk in de vooronderstelde wisk\amend{unde} der 1\textsuperscript{e} orde
het soortbegrip niet geïncludeerd)}
\end{quote}
Translated:
\begin{quote}
{}[\S11] Mathematics of the 2nd 
order
(with the non-lawlike infinitely proceeding sequence and the spread as fruitful specialisation)
may mature
at an arbitrary stadium of the mathematics of the 1st 
order,
whether this stadium includes the notion of species,
and then also the notion of species of the n-th 
order,
or not
(in the old formulation in the 
\german{Math\amend{ematische} Ann\amend{alen}},
evidently
in the presupposed mathematics of the 1st 
order
the notion of species is not included)
\end{quote}

First note that Brouwer describes 
what he here calls mathematics of 
the first and second orders
in the same way he described 
the mathematics resulting from the first and second acts~–
both before and after 1946.
And just as the context of the second act is patently languageless
in its content and for its existence, 
because it presupposes the complete separation of mathematics from language effected by the first act,
Brouwer in BMS115 provides the context of language-independence
to the above quotation in parts  \S12 through \S15.
This confirms that the second order mathematics 
here intended does not depend on language.

It remains to establish that this is the same variety 
as the language\hyp{}independent kind defined in the dissertation,
even though 
in 1907 Brouwer did not yet have
the notions of
choice sequence,
species,
or spread
that serve as examples here.
Here are two arguments.
The first is
a circumstantial but rather suggestive biographical one,
while the second is systematic.

In 1946 and 1947,
an obvious motivation for Brouwer
to look 
at his dissertation again
and read it in light of the developments 
over the decades since
was the 40th anniversary of his doctorate,
announced in newspapers and officially celebrated
with a symposium
on the exact date of
February 19,
1947.%
\footnote{See the group photo made at the event 
and published in \citet[p.~748]{Dalen2013}. 
The speakers were Clay, Mannoury, and Brouwer,
the latter with
\enquote{\dutch{Beginselen en methoden van het intuïtionisme}} 
(\enquote{Principles and methods of intuitionism})
\citep{Arnhemsche1947}.}
The suggestion then is that Brouwer wrote BMS115 with his dissertation
in mind (again).

The systematic argument is that
the role that acts of reflection play in the second-order mathematics of BMS115
and in the second act with which we identified it
(modulo a change of perspective)
qualify that reflection as the language\hyp{}independent second-order mathematics
described in the dissertation.
The formation of the notions
of choice sequence,
species,
and spread,
as well as 
the construction of objects falling under them,
depend on making
previous mathematical acts together with their results
the subject matter of further systematical treatment.
That is,
in general terms:
on reflection,
but in the more specific terms of the dissertation:
on viewing these prior acts mathematically.

Before continuing with BMS115,
we reinforce our identification
of language-independent second-order mathematics
and the second act of intuitionism
by 
accentuating the contrast between the former
and the
\emph{first} 
act. 
It, 
too, 
involves relations to something past;
but differently.%
\footnote{The aside introduced here was prompted by a possible objection brought up by Bruno Bentzen upon reading an earlier version of this paper.}

One of these relations is not a form of reflection to begin with.
On Brouwer's description in~\eqref{L113},
a life moment 
\enquote{falls apart into two things}, 
the earlier thing being
\enquote{retained by memory} 
as the later becomes present.
The automatic awareness of the immediate past 
is what Husserl calls retention.
The original two-ity's internal structure
arises from the difference between 
retentional awareness of a thing
and present awareness of a thing.
That structure
arises passively,
like retention itself:
retention is not a separate act, 
but a passive feature of every act, 
in which the just-past is held as just-past.%
\footnote{\citet{Husserl1966} throughout, but here esp.~p.~118.}
This also explains why in the original genesis of a two-ity,
the order of the things that are part of it
is rigid.

On the other hand,
making a move of time an object of one's attention
does involve reflection, 
in its simplest form.
It is
a voluntary act
of
turning attention to an earlier phase of consciousness and marking it off.
As a result,
that lived phase 
becomes objectified.%
\footnote{\citet[pp.~118–120]{Husserl1966}.}
This object is
\enquote{the two-ity thus born}
in~\eqref{L113},
and it is by divesting it of its qualities in a further voluntary act
that it becomes mathematical.

We make two remarks on the reflection involved here.
First,
it plays no role in the bringing about of the internal structure of a two-ity.
Reflection only thematises the contrast that already exists within it.%
\footnote{%
Tieszen
\citeyearpar[p.~89]{Tieszen2008}
writes that
\enquote{Reflection is already required in order for
there to be a perception of a move of time in the first place}.
Above, I try to be precise about where reflection enters and where it does not yet.
Be that as it may,
Tieszen makes his remark as part of interpreting the form of the two-ity 
as \emph{categorial}
form in Husserl's sense,
guided by the idea that
\enquote{Categorial intuition, as founded intuition, requires acts of both abstraction
and reflection}.
Here I note that Husserl at first indeed saw the form of time as categorial,
but came to reject that idea.
See 
\citet[p.~62n.62]{Atten2024}.}
Brouwer actually found occasion to criticise
an attempt to show that,
by an appeal to reflection,
the original genesis of a two-ity could be achieved
differently than he had described it.
This is in a footnote at the end of his dissertation:
\begin{quote}
The first act of construction has 
two
discrete things
thought together 
\textelp{}; 
F.~Meyer 
\textelp{}
says that
one
thing is sufficient, 
because the circumstance that  I
think of it can be added as a second thing;
this is false, 
for exactly this 
adding
(i.e., setting it while the former is
retained) 
\emph{presupposes the intuition of two-ity}; 
only
\emph{afterwards} 
this simplest 
mathematical system 
\emph{is projected on}%
\footnote{[This is an explicative but correct translation of Brouwer's 
\enquote{\dutch{wordt toegepast op}}, i.e., \enquote{is applied to}.]} 
the
first thing and the 
ego which thinks the thing.
\citetext{\citealp[p.~179n1]{Brouwer1907}, trl.~\citeyear[p.~97n1]{Brouwer1975}, 
emphasis modified}
\end{quote}
Meyer's proposal as analysed by Brouwer depends on an already formed mathematical two-ity,
and can therefore play no role in an analysis of the latter.
Note that this observation does not actually depend on the fact that here
the second thing came about by reflection.%
\footnote{\label{L144}%
Bentzen 
\citeyearpar[p.~82]{Bentzen2025}
appeals to the quoted passage to object
against the identification of Brouwer's perception of the move of time
with Husserl's awareness of succession:
Husserl’s account of succession (naturally) 
requires B to be experienced after A,
while Brouwer nowhere forbids an already given A and B
from being presented to the subject in either order before being thought together
as described here.
However, what Husserl’s account of the awareness of succession is aligned with is 
Brouwer’s account of the original genesis of a two-ity, 
not the voluntary act of applying an already formed two-ity 
to a priorly given thing and another priorly given thing. 
Husserl’s rigid order corresponds to the order in the original genesis, 
and indeed I identify these; 
whereas the freedom inherent in the act Brouwer describes, 
which Husserl of course allows for just as much, is that in the later application.}
Its target is the idea that unity is genetically prior to twoity;
appealing to reflection is a way of trying to exploit that idea.%
\footnote{Brouwer emphasised his own opposite view at the other end of his career,
at the time of his lectures in Cambridge (1946–1951):
\enquote{The inner experience (roughly sketched):
twoity;
twoity stored and preserved aseptically by memory;
twoity giving rise to the conception of invariable unity; \textelp{}}.
\citep[p.~90]{Brouwer1981A}.}

My second remark on the reflection in the genesis of a two-ity as an object
is that it is not the same as that in second-order mathematics,
which,
when language-independent, 
is intentionally directed at 
priorly established mathematical acts.
The reflection in the first act
does not have that specific directedness.%
\footnote{%
In the original genesis of a two-ity, 
it may even so happen that
the
\enquote{things}
in question
were actually mathematical acts
(coming back to mind spontaneously, one after the other).
That does not turn thematisation of this two-ity 
into an act of mathematical viewing.
For the latter,
the
\enquote{things}
must be intended as
mathematical acts,
as the interest that animates this kind of viewing is seeing mathematical structure in them.}
(Hence, in the title of this paper,
\enquote{reflexive mathematics}
and not the wider
 \enquote{reflection in mathematics}.)

We now return to BMS115.
By identifying
the second-order mathematics figuring in it
with the second act,
we have placed the former wholly 
within the intuitive realm opened up by the first act,
because that is where the second act is placed by Brouwer.
It is thus 
well apart from
what for Brouwer is a prime example of 
what lies
outside of it,
the linguistic.
It also agrees with his remark
in a more or less contemporaneous
lecture in 1951
that 
the second act is an 
\enquote{immediate consequence of the selfunfolding}
\citep[appendix, p.~93n]{Brouwer1981A}.

Although in BMS115 Brouwer does not use the term
\enquote{reflection},
it is notably operative in two places.
The first is 
a detail in the way Brouwer wrote the manuscript.
Consultation shows that in the first sentence of
\S11,
Brouwer had first written
that second-order mathematics
 \enquote{\dutch{mag ingrijpen}},
i.e.~may intervene, 
at any stadium of  first-order mathematics;
but then crossed out
\enquote{\dutch{ing}}
to make it read
\enquote{\dutch{mag rijpen}},
i.e.~may ripen.
This is telling,
because
to intervene is to act on something abruptly and 
from the outside,
whereas
to ripen
is natural, internal, continuous growth.

A possible explanation of Brouwer's 
initial choice of speaking of an intervention 
is that it marks the categorial difference 
between acts that reflect on other acts and acts that do not.
But the modification
gives priority to what the acts in question have in common:
they are effected in intuition.
Reflection
is
an epistemic operation that is intrinsic to the mind.
Any mental act opens the possibility 
of subsequent reflection on it.
Being thus genetically continuous with what is reflected on,
applications of reflection involve no addition of a new capacity or new given.

That Brouwer's partial crossing out of the original verb in BMS115,
felicitous, 
is also fortuitous,
in that 
it does not occur
at the nearest morphological boundary
(\dutch{in-grijpen}),
confirms
that
it involved
a more deliberate consideration 
than the word's structure could have prompted.

The other place where reflection becomes topical
is \S6,
and with this we come to the notion of spread.
Brouwer draws a contrast:
\enquote{epistemologically the spread is not essential,
but practically it is for the time being the most fruitful creation
in the epistemological extension of mathematics by intuitionism}.
That \emph{epistemologically} it is not essential is precisely
because the kind of mental act required to introduce the spread
once the basic intuition has been recognised,
is one of reflection.
For
choice sequences become elements of a particular spread
because 
of their
\enquote{\german{gemeinsame Entstehungsart}} \citep[p.~3]{Brouwer1918B},
or,
as he put it around the same time as BMS115,
\enquote{by virtue of their genesis} 
\citep[p.~15]{Brouwer1981A}.
\footnote{Also:
\begin{quote}
In particular, theorems holding in intuitionism, but not in 
classical mathematics, often originate from the circumstance that for mathematical entities 
belonging to a certain species, the possession of a certain 
property imposes a special character 
\emph{on their way of development from the basic intuition, and that from this special character of their way of 
development from the basic intuition}, properties ensue which for classical 
mathematics are false.
\citep[p.~1244, emphasis MvA]{Brouwer1949C} 
\end{quote}
}
And to see that property and to be able to speak of it generally,
we have to make our mental acts objects of our thought,
and in a systematical,
hence (for Brouwer) mathematical,
way at that.

We here note another type of species,
besides spreads, 
whose defining property is that its elements come into being
according to a common method or way of generation,
collections defined by (elementary or generalised)
inductive definitions
(e.g., \citet[p.~22]{Brouwer1918B}).

Reflection is,
in fact,
fundamental in the case of any species
(not only spreads).
A species acquires a certain object as an element 
if and when it has been shown
that that object has the property that in part defines the species.%
\footnote{In part:  For Brouwer the definition of a species at time \(t\) is relative to the objects acquired
by time \(t\). 
New acquisitions of objects with the property in question require re-defining the species,
a point made explicit only late
\cite[p.~142]{Brouwer1952B}.}
On Brouwer's analysis,
a mathematical object acquires a property
in an act that he calls the
\enquote{fitting in}
of one system into another:
\begin{quote}
Often it is quite simple to construct inside such a structure, 
independently of 
how it originated, new structures, 
as the elements of which we take elements of the 
original structure or systems of these, 
arranged in a new way, 
but bearing in mind 
their original arrangement. 
The so-called 
\enquote{properties} 
of a system express the 
possibility of constructing such new systems having a certain connection with 
the given system. 

And it is exactly this 
\emph{fitting in} 
of new systems in a given system that
plays an important part in building up mathematics, 
often in the form
of an inquiry into the possibility or impossibility of a fitting-in satisfying
certain conditions, and in the case of possibility into the various ways in
which it is possible.
\citetext{\citealp[p.~78]{Brouwer1907}, trl.~\citeyear[p.~52]{Brouwer1975}, 
original emphasis, trl.~modified}
\end{quote}
Isolating an act of fitting-in from a concrete case,
i.e.,
seeing it abstractively and seeing it as repeatable
(whenever the conditions for doing so have been or will be met)
is an act of mathematical viewing
that is made possible by reflection,
and then allows for the definition of a species.

Relative to the distinction between unreflecting and reflecting acts, 
there is no difference between single and iterated reflection.
A consequence
is that,
as Brouwer writes in \S11 of BMS115,
an
\(n\)-th order
species 
is still a construction of second-order mathematics.
In other words, 
the two notions of order are distinct.

In  \S11
Brouwer also considers 
the possibility
of including species with first-order mathematics,
while noting in 
\S15
that that notion of species would be different from that
in second-order mathematics.
Presumably it would be a concrete species
that would only collect certain already acquired objects as its elements,
but without seeing it as a 
collection that potentially grows over future stages,
which would require mathematical viewing.%
\footnote{Gödel's contrast,
invoked at the beginning of section~\ref{L125}, seems fitting again:
factual versus essential self-knowledge of reason.}
Brouwer observes in 
\S11
that in
\citep[p.~244]{Brouwer1925A}
he did not include
species with first-order mathematics,
and in fact
BMS115 is the only place I have seen so far
in which this suggestion occurs at all.

Finally,
for the role of reflection in the construction of 
choice sequences 
(in terms of objectivation of a certain process, and subsequent recognition of the construction of an object with a particular mathematical structure in it)
I refer to \citep[section 6.2]{Atten2007}.

Whether Brouwer articulates 
the language-independent reflexivity in mathematics,
of which we now have seen some examples, 
in terms of orders or of acts
seems to be determined by the larger context.
Recall from the previous section that
Brouwer writes about the two acts
when discussing intuitionism as a historical intervention.
In contrast,
when Brouwer  speaks of the 
(language-independent)
two orders,
he has turned fully inward,
without providing historical (i.e., non-intuitionistic) background for contrast.
It fits with this way of seeing the orders and the acts
that in the 
highly general text
\enquote{Guidelines of intuitionistic mathematics},
communicated 
at the meeting of
the Academy of Sciences of March 29,
1947,
and thereby both after the 40th anniversary of the dissertation
and,
as is likely,
after having written BMS115,
neither distinction makes an appearance.
For that one-page text aims to provide
\enquote{guidelines}
for
\enquote{a new practice of creative mathematical work}:
so neither 
to provide a historical perspective 
(associated with \enquote{two acts}),
nor a foundational one
 (associated with \enquote{two orders}).

Between the dissertation and BMS115, 
Brouwer's own use of 
\enquote{second order mathematics} 
is limited to its occurrence in 
\enquote{\german{Intuitionistische Betrachtungen über den Formalismus}}
\citep[pp.~375–376]{Brouwer1928A2}, 
where,
naturally,
it is used only in the language-dependent sense, 
with reference to the hierarchy of 1907.%
\footnote{%
The same holds for
Evert Beth's use of the term in his 1947 paper
\enquote{Semantical considerations on intuitionistic mathematics},
which was communicated to the Academy by Brouwer.
Beth
glosses 
\enquote{the metamathematical method} 
as 
\enquote{Brouwer's 
\enquote{second order mathematics}, 
Hilbert's \enquote{Metamathematik}
or proof theory}, 
and like Brouwer
cites in this context only the hierarchy,
not the two footnotes
\citep[p.~1246]{Beth1947}.
This restriction, 
in Brouwer's case as in Beth's, 
does not entail that either took
the definition of the term 
\enquote{second-order mathematics}
(and, by implication, of \enquote{first order}, which Beth also uses)
to lie in the same pages.
What the references show is that the hierarchy was 
what their respective comparisons with Hilbert 
required them to cite.
In the contexts of their respective papers,
neither had a need to engage with the other variety of second-order mathematics, 
and neither does.}
By contrast, 
the earlier
\enquote{\dutch{Intuïtionisme en formalisme}} 
\citep{Brouwer1912A} 
had described and commented on the formalist project without using the term altogether.

After that occurrence in print in 1928
and its unpublished resurfacing in BMS115 in 1946 or 1947,
the term appears again
in the overview papers
\citep{Brouwer1952B}
and
\citep{Brouwer1954A},
where it occurs together with
\enquote{second act}.
However,
\enquote{second order} 
is used only in the sense of Hilbert's metamathematics.
The following quotation is from the 1954 paper:%
\footnote{The corresponding passage in 
\citet{Brouwer1952B}
is on p.~140.}  
\begin{quote}\label{L119}%
\hspace{\parindent}(3) \emph{The old formalist school.} 
Encouraged by the important part which had 
been played in the above metamorphosis of geometry by the 
\emph{logico-linguistic 
method,} 
the old formalist school merged logic and mathematics into a single 
linguistic science, operating on meaningless words or symbols by means of 
logical rules, thus divesting logic and mathematics of their difference in character 
as well as of their autonomy.

(4) 
\emph{The pre-intuitionist school}
\textelp{}

(5) 
\emph{The new formalist school,} 
by which autonomy and apriority were postulated 
for 
\emph{mathematics of the second order,} 
i.e., for scientific consideration of the symbols 
occurring in purified mathematical language, and of the rules of manipulating 
these symbols. This scientific consideration of language, later on called 
\emph{metamathematics,} 
although using complete induction, apriorizes much less than 
pre-intuitionism. What it seems to have overlooked is that between perfection 
of mathematical language and perfection of mathematics proper, no clear 
connection can be seen.
\citep[pp.~1–2, original emphasis]{Brouwer1954A} 
\end{quote}
The
\enquote{linguistic science} 
he attributes to the old formalist school 
would seem to presuppose 
second-order mathematical activity as well.
The difference may lie in Hilbert's
later explicit recognition that the mathematical
acts applied to language 
are themselves wholly intuitive 
\citetext{\citealp[pp.~165, 174]{Hilbert1922}, referred to in \citealp[pp.~375–376]{Brouwer1928A2}}.
Then while the hierarchy in the dissertation
shows the consecutive phases when not confused,
the characterisations in 1952 and 1954 show 
how the named schools viewed the matter themselves.

While it is true that these papers give no hint that 
second-order mathematics was used earlier on
also in a different meaning
(1907, 1946),
for the introduction as such
of choice sequences and species
the construal in terms of acts in these papers works equally well.
And as remarked above,
given the perspective from which Brouwer had chosen
to discuss intuitionism in these papers,
he had an independent preference
for the two acts.

Thus, we see that,
over time,
one of
Brouwer's reasons for emphasising reflection
shifts,
corresponding to the internal development of intuitionism.
In 1907,
expressed in terms of the two orders,
the distinction between the unreflected and the reflected
serves
to warn that failure to respect them
invites epistemological fallacies.
But when later
expressed in terms of the two acts,
there is no such warning, 
and instead
attention is drawn to the fact that reflection opens up 
an ontological field.

\section{Further implicit second-order mathematics after the dissertation}%
\label{L120}


In this section we will see applications
of language\hyp{}independent second-order mathematics
from after the dissertation
that exploit further data that it makes available
than those used in the introduction of species
and choice sequences as such.
But like those,
the applications remain implicit
in that Brouwer does not use the term
\enquote{second-order mathematics}
when describing them.
The point of these examples,
however,
is that they show 
not only
that Brouwer keeps
relying on the same mechanism,
but that he keeps exploring its potential.
In one of them
(the Bar Theorem) 
he distinguishes
what we here interpret as second-order mathematics
explicitly
from 
(Hilbertian) 
metamathematics.

Clearly if one starts from the idea that mathematics is first of all an act,
then every mathematical object and every property it has
will ultimately be analysed into acts.
This does 
not make all mathematics second-order:
the relevant distinction here is between
objects and properties 
whose 
mathematical consideration must involve earlier mathematical acts as objects 
and those that allow for abstraction from those acts.
Good examples of the latter
are objects and properties that have immediate
counterparts in foundational
frameworks that are not based on acts
(e.g., neutral constructivism, or constructivism considered as a special
part of classical mathematics).
On the other hand, 
for Brouwer those that do not have such counterparts
are no less mathematical for it.
(This enables him to speak of mathematical results
that are based on such objects and properties
as results of 
\enquote{modern mathematics} 
\citep[appendix, p.~92]{Brouwer1981A}.)

We saw above that choice sequences and species as such
are objects of second-order mathematics.
The objects chosen or collected in them
may well be ordinary mathematical objects.
But a different possibility is a construction process of them in which
earlier acts enter as objects.
For example,
in the choice sequences figuring in 
Creating Subject arguments
(Brouwer-Kripke sequences)
typically the elements chosen are rational numbers,
but which number is chosen at a given stage depends
on both that stage and whether by that stage a certain proof act has occurred.
And in the construction of the
species that make up
Brouwer's infinite mental proofs
(\enquote{\german{gedankliche Beweisführungen}}),
best known from his demonstration of the Bar Theorem,
many acts 
(of immediate inference)
enter as objects,
furthermore in a particular ordering.
I will not go into their details here,%
\footnote{For discussion and references on Creating Subject arguments,
in the respect relevant here,
see 
\citet{Atten2018};
similarly, 
on the Bar Theorem,
\citet{Sundholm.Atten2008}.}
but remark that these,
in their mathematical viewing of
earlier mathematical acts,
 are further examples of
language\hyp{}independent second-order mathematics,
with major mathematical implications.

It should be noted that while a definition of a mental construction~–
here:
of a choice sequence, spread, or other species~– 
is obviously expressed
in language,
this does not make the existence of such an object 
dependent on that language.
As Brouwer wrote in one of the last notebooks
in which he worked towards his dissertation,
around 1906,
\begin{quote}
(Cantor)  \enquote{\german{Von jedem beliebigen Object muss man angeben können, ob es
seiner Definition zufolge der Menge angehört oder nicht}}. 
Nonsense. 
Mathematics knows of no arbitrary objects,
except in so far as one has built them oneself;
and a definition may only be a restriction on the act of building,
after which it must be possible again to do the building intrinsically
\textelp{}  
It is just that the act of building is restricted by the definition.
[Brouwer, notebook VII-23, trl.~MvA]%
\footnote{\dutch{(Cantor) 
\enquote{\german{Von jedem beliebigen Object muss man angeben können, ob es
seiner Definition zufolge der Menge angehört oder nicht}}. 
Larie. De wiskunde
kent geen beliebige Objecte, dan de zelf opgebouwde; en de definitie mag alleen
zijn een bouw-beperking, 
waarna de intrinsieke opbouw weer mogelijk moet
worden  \textelp{}  
 Alleen is door de
definitie de bouw beperkt.}}
\end{quote}
So before the construction,
the definition serves to narrow down our construction acts,
and, 
afterwards,
to express a proposition that has been made true by that construction.
But a definition cannot bring about a mathematical object 
that would not be constructible from the basic intuition without it.

Mathematical acts applied to 
(necessarily: objectified) 
mathematical
acts may well be called 
\enquote{metamathematics}.
Heyting actually used that term
with reference to the Fan Theorem,
which Brouwer demonstrated as a
direct consequence of the Bar Theorem.
Of course,
Heyting does so in full awareness of the different and more established
Hilbertian meaning of that term:
\begin{quote}
\selectlanguage{french}
La notion de suite indéfiniment prolongeable, 
appelée aussi plus brièvement, 
mais moins correctement,%
\footnote{\english{This is a genuine philosophical difference
between Brouwer and Heyting,
but also one that is orthogonal to the topic of the present paper.}}
suite de choix,
et celle de déploiement 
[\english{i.e., spread}]
sont caractéristiques pour les mathématiques intuitionnistes. 
C'est par rapport à ces notions 
que s'applique une méthode qu'on pourrait appeler métamathématique, quoiqu'elle ne réponde pas à ce que l'on entend généralement par ce mot.

\textelp{}

Mais puisque l'hypothèse ne consiste pas en un fait 
mais en la démonstration d'un fait, 
on pourrait 
en principe utiliser la forme que cette démonstration 
peut avoir pour en déduire des résultats. 
Voilà justement ce que Brouwer a fait dans sa démonstration du théorème de l'éventail.
\textelp{}

Je ne veux pas insister sur les détails de la démonstration du théorème de l'éventail ; 
je me borne à remarquer que les démonstrations mathématiques y sont considérées elles-mêmes comme 
objets de recherche mathématique ; 
c'est en ce sens que la méthode se rapproche 
de la métamathématique de Hilbert.
Bien entendu, 
il n'y a pas de séparation entre les mathématiques propres 
et la métamathématique, 
la dernière étant complètement intégrée dans les mathématiques.
\selectlanguage{english}
\citep[pp.~103–104]{Heyting1962A}
\end{quote}
That last remark can only be made with
\enquote{\french{métamathématique}}
in the sense Heyting gives it here.

While Heyting draws attention to the analogy that exists with Hilbert,
Brouwer in a well-known comment of his own on 
his demonstration of the Bar Theorem
rather points to the disanalogy that also exists:
\begin{quote}
\german{Genau so wie im allgemeinen 
wohlgeordnete Spezies 
mittels der beiden erzeugenden Operationen aus Urspezies 
(vgl.~meinen Aufsatz 
\enquote{Zur Begründung der intuitionistischen Mathematik III}, 
Math.~Annalen 96, S.~451) 
werden insbesondere mathematische Beweisführungen 
mittels der beiden erzeugenden Operationen 
aus Nullelementen 
und der Intuition unmittelbar gegebenen Elementarschlüssen hergestellt 
(wobei allerdings die Beschränkung besteht, 
daß immer ein letzter Elementarschluß
auftritt). 
Diese gedanklichen, 
im allgemeinen unendlichviele Glieder aufweisenden 
mathematischen Beweisführungen dürfen mit ihren endlichen, 
notwendigerweise inadäquaten, 
mithin nicht zur Mathematik gehörenden sprachlichen Begleitungen nicht 
verwechselt werden. 

Die vorstehende Bemerkung enthält mein Hauptargument gegen die Ansprüche 
der Hilbertschen Metamathematik.}
\citep[p.~64n8]{Brouwer1927B}
\end{quote}
What Heyting and Brouwer both emphasise is that the whole operation remains within intuitive mathematics,
and that distinguishes it from 
the language\hyp{}dependent variety of 
second-order mathematics that is Hilbertian metamathematics.

\section{Against Bentzen's interpretation of the second order}%
\label{L103}

Claim~\ref{L137}
in our introduction,
and in particular the existence of second-order mathematics 
that reflects on languageless mathematical acts,
was not so much 
\emph{elaborated} 
but 
\emph{used}
in an account of induction in
\citet[sections 3, 4.1]{Atten2024},
and then criticised in \citet[section 3]{Bentzen2025}.
We will see that on his interpretation,
\begin{enumerate}

 \item    There is only one kind of second-order mathematics, 
and it is essentially language-dependent.
It is \enquote{synonymous with metamathematics} 
\citep[p.~72]{Bentzen2025}.

 \item  The footnote on p.~98 of the dissertation and the hierarchy in its chapter 3 support this view.
\end{enumerate}
In the following,
the untenability of that interpretation
is discussed at leisure,
in defence of that account I gave,
but first of all for the occasion it provides
to bring out further
the philosophical significance of connections
among Brouwer's remarks on second-order mathematics
in the hierarchy and the two earlier footnotes,
as well as between these and other remarks by Brouwer.

\subsection{The hierarchy}%
\label{L108}

I begin by commenting on two internal aspects of 
Brouwer's hierarchy
in their bearing on Bentzen's interpretation
of second-order mathematics.

My first remark 
must, 
at this precise point in my argumentation,
remain a conditional.
Consider the first phase,
quoted in~\eqref{L136}
above.
\emph{If}
there is a second-order mathematics whose existence does not depend on language,
which is what I affirm and Bentzen denies,
then it will belong in this first phase of the hierarchy.
For recall from 
section~\ref{L125}
that 
the declared purpose of showing the hierarchy is
to analyse (early) Hilbert's metamathematical approach
to the foundations.
With the scope thus restricted,
whatever may happen within language\hyp{}independent mathematics
will all be indistinctively categorised in its first phase,
whose formulation neither indicates nor suggests
that the mathematics in this \emph{phase} must correspond to that 
of the first \emph{order};
the criterion is rather intuitiveness.
That Brouwer does not make the place of language-independent
second-order mathematics explicit in this list
would then be because 
that is not needed to explain
the problem that arises in
\enquote{the logical treatment of mathematics}.%
\footnote{%
In Brouwer’s last notebook towards his dissertation
\citepalias[notebook IX, p.~1]{Brouwer.Papers}, 
there are two drafts of what would become the hierarchy of chapter 3. 
(These are the only drafts that I am aware of.) 
The first draft defines and uses the language-dependent variety of second-order mathematics,
 not by that term, 
but writing
\enquote{Mathematical viewing of mathematical language = 2nd mathematics = \(^2W\) (Peano, Hilbert)}
(\enquote{\dutch{Wiskundig bekijken der wiskundige taal  = 2e Wiskunde  = \(^2W\) (Peano, Hilbert)}}).
It is followed by a list of brief comments on each stage;
\(^3W\)
also
occurs there.
The first draft and the list of comments on it are crossed out. 
The second draft is not, and writes of
the
\enquote{linguistic parallel of the attempts at building}
and the 
\enquote{re-constructing}
of it
(\dutch{de taalparallel van de bouw-pogingen}, \dutch{nabouwen}),
again naming Peano and Hilbert.
The term 
\enquote{order}
does not occur on this page,
nor is 
a language-independent variety
mentioned or described.
But, as just remarked, in this particular context there is no need for that at all.}

My second remark
concerns Bentzen's claim
that 
\begin{eqquote}\label{L142}%
Second-order mathematics is officially
introduced in the middle of a meticulous examination of the eight stages that
Brouwer believes are 
\enquote{confused in the logical treatment of mathematics}.
\citep[p.~72]{Bentzen2025}
\end{eqquote}
That crucially involves his idea that
phase 1
consists only of first-order mathematics:
\enquote{The
first and second stages consist of first-order mathematics 
and its communication respectively.}
\citep[p.~77]{Bentzen2025}.
Without,
at this point, 
going into the question whether that claim is correct,
I note that 
Bentzen is finding a closure that cannot
simply be read off from Brouwer's text.
First observe about phase 4
that nothing in Brouwer's language there
expresses or signals,
beyond the fact that here we have second-order mathematics,
that this is all it is.
But absent that,
nothing in the presentation of the hierarchy itself
indicates that
in phase 1,
the 
\enquote{building of intuitive mathematical systems}
must be 
limited to first-order mathematics.
(On Brouwer's italicisation of \enquote{second} in phase 4,
see the next subsection.)

By itself,
then,
this hierarchy
provides insufficient ground for the conclusion Bentzen draws from it as shown
in~\eqref{L142},
i.e., that phase 4 defines second-order mathematics.
That is not yet to say that that conclusion
is incorrect,
but its justification would need 
a further ingredient from elsewhere.
In fact,
Bentzen believes that his conclusion finds confirmation 
in the footnote on p.~98 earlier in the dissertation.
A charitable reading of his argument, then,
will take that confirmation to be,
in fact,
a missing ingredient.
I will now argue that that footnote does not supply it.%
\footnote{One issue that I will not go into is this.
Bentzen takes over
the translation in 
\emph{Collected Works},
including the characterisation
of phase 4 as that of
\enquote{the logical construction}.
He considers it
\enquote{apt}
to use the latter term,
pluralised, 
as a name for
second-order constructions
\citep[p.~77]{Bentzen2025}.
In footnote~\ref{L131}
above,
it was noted that in fact 
\enquote{logical}
here
is a mistranslation,
and that the correct
\enquote{logistic}
for Brouwer
has scope over all mathematical language.
But then the occurrence of 
\enquote{the logical construction} in the translation may
not have the philosophical import Bentzen takes it to have.
The matter is not essential to my argument, 
which turns on 
dependence or independence of language as such.}

\subsection{The first footnote}%
\label{L115}

Bentzen takes the first footnote to be secondary to the hierarchy.
I will here argue that this view is mistaken,
and that the dependency relation that indeed
exists between them
is the opposite:
in the footnote we see a general definition,
coming in two kinds,
whereas in phase 4 of the hierarchy we see an application
of one of the two.

I will first discuss the placement of the footnote,
and then its content.

Bentzen writes:
\begin{eqquote}\label{L107}%
This is surely a philosophically interesting footnote,
but without a proper discussion of the hierarchy that Brouwer is pointing to,
it appears to be taken out of context. 
\citep[p.~76]{Bentzen2025}
\end{eqquote}
A first observation in the opposite direction is that
if the context in which a long footnote on p.~98
must be understood depends on
the presentation of a hierarchy 75 pages further on,
one would have expected 
Brouwer to make sure that the reader 
understands that from the beginning;
but the reference comes only at the end,
and in no more emphatic,
nor more specific,
words than
\enquote{Cf.~in this connection
the developments of the third chapter}.
(In contrast,
in the dissertation
Brouwer uses the device of cross-referencing by page number
no fewer than 15 times.)

To see what the proper context for that footnote is,
we have to consider its purpose.
Recall from section~\ref{L106}
that the footnote aims
to provide a
clarification
that is internal to 
Brouwer's foundations.
The purpose of presenting the hierarchy,
in contrast,
is  to make
a comparison 
with an approach 
external to them,
\enquote{the logical treatment of mathematics}.
A general idea to apply now would be that internal clarifications
do not demand
external comparisons
for context.
While I think that this is the idea to invoke,
in dealing with a specific text 
one has to reckon with the possibility that 
the text setting up the external comparison
gives,
in intention or effect, 
internal clarifications 
that might provide context to clarifications of that same kind  elsewhere.

But in the case at hand,
it can be argued against that possibility
that
the footnote meets its purpose 
in a manner that allows the reader fully to understand it
without consulting any later text in the dissertation.
What makes this possible is that
the footnote at its beginning
characterises
second-order mathematics
thus:
\begin{eqquote}\label{L109}%
second-order mathematics,
which is \emph{mathematical viewing of mathematics} and  
\emph{of the language of mathematics}
\citetext{\citealp[p.~98n1]{Brouwer1907}, trl.~as in~\eqref{L133}, emphasis amended}
\end{eqquote}
By what we just observed upon quoting~\eqref{L107},
neither the place nor the content of the footnote's
reference to later text
manifests to the reader that 
the characterisation in~\eqref{L109}
should not be taken
as the overt definition that it
appears to be.
By
\enquote{appearance},
I here mean the form
of the 
characterisation:
\enquote{this, which is that}.
But I also mean
the typography:
the choice to italicise not
the term
\enquote{second-order mathematics}
but
the terms following it~–
\enquote{this, which is \emph{that}}~–
serves to mark the explicative character of the latter.
In contrast,
by what we noted at the end of section~\ref{L108},
the reader who follows up Brouwer's forward reference at the end of the footnote,
and towards the closing of chapter 3 finds 
the mention of second-order mathematics in the hierarchy,
will find no language indicating that what is given there is actually the definition;
and only a single italicised term in
\enquote{a new mathematical system of the \emph{second} order}.
(On \enquote{the}, see footnote~\ref{L134} above.)

What I have argued here amounts to saying that
instead of the hierarchy providing the context for the footnote,
the hierarchy presupposes the footnote,
because it is the latter that defines second-order mathematics.
It was possible to argue this 
without going into the exact meaning of~\eqref{L109},
and in particular the question
has not been addressed yet
whether the definition includes a further kind of second-order mathematics
than the one figuring in the hierarchy.
Of course,
if that proves to be the case,
that would be further confirmation 
that it is not the hierarchy that defines second-order mathematics.

I therefore now turn to the content of the footnote.
Bentzen writes:
\begin{eqquote}\label{L105}%
Van Atten seems to conclude from the incomplete footnote that the kind
of second-order mathematics that the synthetic a priori judgments belong to
is necessarily the mathematical consideration of mathematics and not of its
language. 
This is clearest when he claims that in 
\enquote{this type of second-order
mathematics, we turn our regard to our mathematical acts as we carry them
out over time} 
\citeyearpar[p.~53]{Atten2024}. 
Yet, the rest of the footnote reveals a correlation
between the construction of 
\enquote{mathematical systems} 
and the language of 
\enquote{mathematical symbols, words or ideas} 
in second-order mathematics. 
\citep[p.~76]{Bentzen2025}
\end{eqquote}
That last sentence is a conclusion drawn from Brouwer's phrase
\enquote{there one
meets with causal connections in the way in which mathematical
systems on the one hand, mathematical symbols, words or ideas on
the other hand, succeed one another}.%
\footnote{As it occurs in the \emph{Collected Works} which Bentzen uses; see~\eqref{L135}.}

But by section~\ref{L106}
above,
in particular the comments on
\eqref{L118}~and~\eqref{L100}, 
Brouwer cannot be read here as saying
that there are,
to use Bentzen's term for a moment,
\enquote{correlations}
between one domain and another domain.
Instead,
Brouwer is saying
that there are correlations within each of the two domains.
This also answers another remark of Bentzen's:
\begin{quote}
But nowhere in the passages from Brouwer that van Atten quotes in
his paper is there indication that in second-order mathematics 
our mathematical acts are objectified. 
\citep[p.~78]{Bentzen2025}
\end{quote}
The footnote itself provides the indication;
let me develop this point.

One may distinguish between a claim that in Brouwer 
languageless mathematical acts get objectified at all,
and a claim that 
one kind of
second-order mathematics
depends on that.
The first claim follows directly from Brouwer's conception of mathematics as an act.
For to see,
let alone give linguistic expression to,
any property of 
any act,
we must form an intention directed to that act;
and that is itself to treat an act as an object.

The\label{L128}
same relation between intentionality and objectification
is missed in a remark by Bentzen about
(my reading of)
the following passage in Brouwer:
\begin{quote}
there
are elements of mathematical construction
that
in the system of definitions
must remain irreducible,
and which therefore,
when communicated,
must be understood from a single word,
sound, or symbol;
\emph{they are the elements of construction that are
immediately read off from the Ur-intuition}
or intuition of the continuum;
concepts such as
continuous,
unity,
once more,
\emph{and so on}
are irreducible.
\citetext{\citealp[p.~180]{Brouwer1907}, trl.~1975, p.~97, modified, emphasis MvA}
\end{quote}
(The
\emph{Collected Works}
instead of the direct translation
\enquote{read off}
have
\enquote{conceived in},
which is epistemologically misleading.)
Bentzen comments:
\begin{quote}
After a brief digression on an objection by Mannoury at Brouwer’s thesis
defense, van Atten returns to the first passage above but reads it rather literally, 
seemingly treating \enquote{and so on} as if it were an actual construction object
in Brouwer’s ontology. 
This perhaps represents an anticipation of his thesis
that iteration is an object of intuition. 
The objectification is apparent in how
he interprets Brouwer’s view that some elements of construction 
that immediately arise from intuition are irreducible. 
According to van Atten, 
this implies
that Brouwer held that 
\enquote{the existence of this element of construction cannot be
proved, but is \enquote{read off from the Ur-intuition}} [van Atten, 2024, p.~52]. 
Intuitionistically, 
the entities whose existence we either prove or fail to prove must
possess the ontological status of objects. 
But nowhere in the first passage is
Brouwer speaking of existence and proof in this sense. 
Brouwer refers to 
\enquote{continuous}, 
\enquote{entity}, 
\enquote{once more}, and 
\enquote{and so on} 
as notions and not objects.
\citep[pp.~74–75]{Bentzen2025} 
\end{quote}
This calls for two remarks.
First,
I am not 
\enquote{treating \enquote{and so on} as if it were an actual construction object};
I am taking it to follow from Brouwer's remark that the
\enquote{elements of mathematical construction [\enquote{\dutch{bouwing}}]}
are not themselves constructed by us,
but are \emph{given} to us;
their existence is not amenable to mathematical proof,
just as the existence of the Ur-intuition, 
of the empty twoity, 
of the act of self-unfolding 
are not.
Rather,
their existence is constitutive of what mathematical constructibility,
and correlatively mathematical provability, 
are.

Second,
to say anything at all about
\enquote{the elements of construction that are
immediately read off from the Ur-intuition}
is to form intentions directed to them,
and thus to treat them as objects,
however abstractively.
That does not mean that they have to be
\enquote{actual construction objects}.
In this regard,
the following remark by Brouwer is instructive:
\begin{quote}
The simplest causal sequences which man 
can perceive have in reality for their mathematical substratum only 
time
as a 
one­dimensional intuitive continuum; 
it does not matter that in them 
\emph{no other objects, 
that is invariants, 
than time itself}, 
appear.
\citetext{\citealp[pp.~104–105]{Brouwer1907}, trl.~\citeyear[p.~64]{Brouwer1975}, emphasis MvA}
\end{quote}

This objectification should not, 
however, 
be confused with second-order mathematics. 
One can consider the results of mathematical acts 
while abstracting from the acts that produced them, 
and this is indeed routine. 
The here relevant form of second-order mathematics arises when the acts themselves 
are made the object of mathematical viewing: 
when they are viewed systematically with an eye to their structure, 
their repeatability, or the range of what can be constructed on their basis.

As, 
so to speak, 
a converse of objectification,
in intuitionism to intend a mathematical object or a relation 
comes with the intentional implication
of acts in which it is brought to givenness starting from the basic intuition.
Even 
to see an object as a construction out of certain others, 
it is not enough to see those objects
in a temporal order;
together with those objects,
we must see the acts that led from one to the other.



Regarding Bentzen's first sentence in~\eqref{L105},
in
\citet{Atten2024}
I did not come to my conclusion 
\emph{from} 
the incomplete footnote.
It happened the other way around:
I decided to introduce the ellipsis because
a reading of the complete footnote 
made it clear
that one part is a specification of the one of the two kinds
of second-order mathematics
that has
\emph{no} 
bearing on Brouwer's conception of induction,
the topic of that paper.
This finds further confirmation in an analysis of the second footnote,
to which I now turn.

\subsection{The second footnote}%
\label{L116}

Brouwer's other and later footnote about second-order in the dissertation,
quoted in~\eqref{L104},
qualifies the three judgements quoted in~\eqref{L101}
as judgements of second-order mathematics.
As we have seen,
according to Bentzen,
second-order mathematics is
\enquote{synonymous with metamathematics} 
\citep[p.~72]{Bentzen2025}
and must
be understood as all taking place in phase 4 of the hierarchy.

The second-order mathematics that Brouwer observes in phase 4 
unambiguously takes in view only 
uninterpreted language: 
the 
language
left after intentionally
excluding from thought the mathematical buildings and relations that
it had accompanied in phase 3.
The act of applying second-order mathematics to this
uninterpreted language
results in the identification of structures in it and a mathematical system to generate
uninterpreted language instantiating them. 
In contrast,
what is needed for an interpretation of Brouwer's second footnote
is a second-order mathematics in which,
as Brouwer says, 
\enquote{the basic intuition is presupposed \emph{in} what is viewed},
or,
as translated in the
\emph{Collected Works},
\enquote{\emph{in} that which is contemplated}
(emphases mine).
Correspondingly,
the potential for committing a fallacy
that Brouwer signals is different in the two cases:
in the hierarchy,
it consists in ascribing priority over intuitive mathematics to language,
in the second footnote,
in circularity.

Bentzen  calls this second footnote
\enquote{intriguing}
\citep[p.~75]{Bentzen2025}
and realises that it
seems to go directly against his interpretation of second-order mathematics:
\begin{quote}
Is Brouwer not
claiming that second-order mathematics 
can be arrived at by directly contemplating one’s mathematical activity 
without the mediation of language?
\end{quote}
But he claims that this is only apparent.
\begin{quote}
If his
hierarchy of stages is to be taken seriously, as I think it should be, we must
ask ourselves at what stage is this mathematical contemplation located.
The
first and second stages consist of first-order mathematics and its communication respectively. 
The third stage is said to involve the 
\enquote{mathematical study of language}
and thus the fourth can be described on similar lines 
as the mathematical study of logical constructions. 
The latter description echos Brouwer’s
disjunctive characterization of second-order mathematics as the 
\enquote{mathematical
consideration of mathematics or of the language of mathematics} 
\citeyearpar[p.~98, fn.~1]{Brouwer1907}
because logical constructions have mixed mathematical and linguistic
components.
If this is correct, 
the mathematical contemplation concerns logical
constructions, 
which, 
as I already argued, 
are themselves language-dependent.
\citep[p.~77]{Bentzen2025}
\end{quote}
The earlier argument for that language-dependence is:
\begin{quote}
But I am not claiming that logical constructions are linguistic entities. 
My point is that logical constructions are language-dependent
in that they come into being by 
\enquote{imitating} 
the logical linguistic structures that
we observe in our mathematical study of language. 
Thus, 
their very existence
hinges on the observation of such logical linguistic structures.
\citep[p.~77]{Bentzen2025}
\end{quote}
In short,
Bentzen is arguing that what is being viewed mathematically in the second footnote
depends,
for its existence,
on priorly used language,
because that is the case for the second-order mathematics in phase 4 of the hierarchy
and the hierarchy defines what second-order mathematics is.
He furthermore takes the first footnote to support this view.

But as I have set out in section~\ref{L115},
the first footnote does not offer that support;
the definition of second-order mathematics is given in that footnote itself,
as coming in two kinds;
and phase 4 of the hierarchy only shows an application of one of them.
Taking the hierarchy seriously also means respecting its range of application.
Once we do that,
the second footnote is not seemingly inconsistent with the hierarchy,
but simply invokes the second-order mathematics  that plays no role in it.

Symmetrically,
when Brouwer 
writes,
after the presentation of the hierarchy,
\begin{eqquote}\label{L114}%
For that matter, even the stages mentioned above, from the third on, are 
deprived of mathematical significance. Mathematics has its place only in the first; 
in practice it cannot remain aloof from the second, but this stage remains 
an unconscious non-mathematical act. It may afterwards be guided and supported by 
\emph{applied mathematics}, but it can never obtain priority relative 
to intuitive mathematics.
\citetext{\citealp[p.~175]{Brouwer1907}, trl.~\citeyear[p.~95]{Brouwer1975}}
\end{eqquote}
he is not indicating,
as Bentzen thinks,
\enquote{that second-order mathematics lacks mathematical significance} 
\citep[p.~72]{Bentzen2025}.
He is indicating that
the variety 
of second-order mathematics
that he in~\eqref{L114}
indirectly refers to,
that in phase 4,
has no mathematical significance.
The mathematical significance of the judgement that induction is correct
finds confirmation
in Brouwer's 
\enquote{\dutch{Stelling II}}
attached to his dissertation:
\begin{quote}
The admissibility of complete induction cannot only not be proved, 
but it
ought neither to be considered as a separate axiom nor as a separately seen
intuitive truth. 
Complete induction is an act of mathematical building
that is already justified by the basic intuition of mathematics. 
\citetext{\citealp[loose leaf, \dutch{Stelling II}]{Brouwer1907}, trl.~\citeyear[p.~98, modified]{Brouwer1975}}
\end{quote}
And we see here
the distance of the second-order mathematics involved
from that in phase 4:
To make the correctness of complete induction evident
we must begin by seeing it as the language\hyp{}independent mathematical act that it is.
While that requires us
to reflect on it 
(thereby objectifying it),
the capacity to reflect is intrinsic to the mind
and therefore brings in nothing extra-mental,
in particular nothing linguistic.
We then trace
the structural properties of this act
back to the basic intuition of mathematics.
No language is involved,
let alone an act of formalisation.

It is once we have had
our insight into the possibility 
of this or that construction act
(or, derivatively, object)
that we may give expression to it in words.
But in this case,
what the insight is into is dependent on language
neither for its content nor for its existence.
It is therefore incorrect to say that
\enquote{Due to its inherent
language dependence, 
even the second-order mathematical analysis that van
Atten offers to explain the objectification must be mediated by language}
\citep[p.~78]{Bentzen2025}.
In fact,
Bentzen's interpretation was implausible from the outset:
would Brouwer really be saying that
the account of the synthetic a priori judgements
in intuitionism,
those that he qualifies as
\enquote{read off as mathematical possibilities of building 
on the ground of the basic intuition of time or many-oneness},%
\footnote{See the comment to his examples in~\eqref{L101} 
above, and its footnote~\ref{L132}.}
passes through the logistic and Hilbertian phase of constructing 
an uninterpreted formal system?

A first step on Bentzen's path to his interpretation
seems to have been the observation that at the end of the second footnote,
Brouwer writes that the a priori judgements he listed
\enquote{belong to what we will call in the next chapter
\emph{mathematics of the second order}}.
Upon quoting that myself in~\eqref{L104}
above,
I noted the remarkable fact 
that Brouwer in the second footnote
writes as if the first does not exist,
and offered a hypothesis as to what had happened,
based on circumstantial evidence.
Here I add that
although it is true that the hierarchy is in fact the only place in chapter 3 
where second-order mathematics is referred to,
the generality of the reference in the second footnote 
is consistent with the idea that when writing that footnote 
it was only Brouwer's general plan yet.
(In the discussion of footnote 1 in section~\ref{L115},
Brouwer's ample use of specific page references
in other cases was observed.)

While the consideration in the preceding paragraph may have to remain hypothetical,
it comes as an addition, 
not as a presupposition, premiss, or part, 
of an interpretation of the two footnotes and the hierarchy
that unlike Bentzen's is consistent with their grammar,
shows that the second footnote is not even seemingly inconsistent with the hierarchy,
and coheres with other statements in and around Brouwer's dissertation.

With my rejection of
Bentzen's interpretation
of second-order mathematics
also comes a rejection of
his criticism of \citet{Atten2024},
in so far as his criticism depends on that interpretation;
and replacing that with the interpretation of the two orders in section~\ref{L106}
does not save his remarks.%
\footnote{There are problems also with his consideration of the
phenomenological explication (section 4 of his paper);
one I discuss in footnote~\ref{L144} above.}

\subsection{Corroboration from BMS115}%
\label{L117}

In the rejection of Bentzen's interpretation 
in the previous three subsections,
no appeal was made to
BMS115.
If one
accepts the historical and systematical arguments in
section~\ref{L111}
above for the conclusion that the 
\enquote{orders}
in BMS115
are the same as those in the dissertation,
then this manuscript 
corroborates
that rejection,
in two ways.

First,
it qualifies
the introduction of
choice sequences
and spreads
as 
second-order mathematics.
On Bentzen's interpretation of the latter,
this would then occur
in phase 4 of Brouwer's hierarchy,
where metamathematical
\enquote{logical constructions}
are made;
but clearly choice sequences and spreads are not that,
and Brouwer emphasises in
\S12 to \S14
that in this setting no language is involved at all.
Furthermore,
as Bentzen recalls,
from phase 4
\enquote{mathematical significance is absent}
\citep[p.~78]{Bentzen2025};
but clearly in the introduction of
choice sequences and spreads 
mathematical significance is present:
\begin{enumerate}
\item it was
an enrichment of the ontology of intuitionistic mathematics,
 and
\item 
it led to a breakthrough in that mathematics;
as Brouwer puts it in \S6,
\enquote{practically it is for the time being the most fruitful creation
in the epistemological extension of mathematics by intuitionism}.
\end{enumerate}

The second way consists in the fact that
Bentzen's interpretation
seems to have no explanation to offer
for Brouwer's replacement,
in \S11,
of
\enquote{\dutch{ingrijpen}}
by
\enquote{\dutch{rijpen}}.
(I gave mine in section~\ref{L111}.)

\section{Conclusion}

I have argued that where Brouwer distinguishes
a language\hyp{}independent
second
\enquote{order}
in mathematics
and also a second
\enquote{act},
these distinctions are not independent,
but different articulations of
the reflexivity of intuitionistic mathematics.
We have seen the same pattern with two terms outside
Brouwer's own publications:
\enquote{principles}
 in a remark he contributed to Fraenkel's book,
and 
\enquote{\french{cycles}}
 in BMS115.

To be sure,
these terms are not all synonymous but refer to different aspects of mathematical content:
\enquote{order} 
and 
\enquote{cycle} 
relate to a classification within mathematical content as such,
\enquote{act} 
to the bringing about of that content,
and 
\enquote{principle} 
to its place in the edifice of mathematics.
In all of these cases,
the distinction between a
\enquote{first}
and a
\enquote{second}
articulates the possibility of engaging in mathematical acts 
either without or with applying
 them to earlier mathematical acts,
 as opposed merely to the results obtained in the latter.

The distinction of the two orders 
is more encompassing 
than that of the two acts,
since there is no language-dependent act
but there is the language\hyp{}dependent variety of second-order mathematics.
My general claim about articulations of reflexivity
is of course not concerned with the latter.

We noted that Brouwer's use of different terms
is connected with a difference in context and purpose.
In particular,
he speaks of
\enquote{orders}
when treating intuitionistic mathematics internally,
and of
\enquote{acts}
when presenting intuitionism historically, 
in contrast with (the tradition of) classical mathematics.
We also saw that Brouwer's emphasis on reflection initially serves
the purpose of avoiding confusion,
but then that of bringing out its ontological potential.

Finally,
we have discussed 
grammatical,
textual,
and philosophical
reasons why Bentzen’s interpretation 
of second-order mathematics as necessarily
language-dependent cannot be maintained.
We then saw corroboration of this in
manuscript BMS115.
And while we noticed several instances where
the translation of Brouwer's dissertation that Bentzen relied on,
that in the
\emph{Collected Works},
was unhelpful or inaccurate,
that was not essential to the criticism;
in particular,
the translation there of Brouwer's first footnote is correct.
One consequence we noted is that
the part of Bentzen's criticism of 
the Brouwerian account of induction in
\citet{Atten2024}
that he bases on his interpretation
cannot be accepted either.

Once it is seen that in his dissertation
Brouwer recognised the language\hyp{}independent variety 
of second-order mathematics, 
it can also be seen
that 
the possibility of the later
second act was present there,
even though the specific ontology opened up by the latter
depended also on further developments.
The thread running through Brouwer's development of intuitionism
is a possibility for reflexive mathematical activity, 
first articulated as the second order (the dissertation),
then as the second act (the Berlin lectures),
then as the second order again (the 1946 manuscript),
and finally as the second act again (the Cambridge lectures, and publications from the 1950s).

\section*{Acknowledgements}

It is a great pleasure to dedicate this paper
to Carl Posy,
who many years ago welcomed me to his conversation,
first as a philosophical interlocutor and soon also as a friend. 
I am grateful to the staff at the
\dutch{Noord-Hollands Archief}
in Haarlem,
where Brouwer's archive is kept,
for their generous assistance,
and to
Erik Heijerman for an exchange about his transcription of BMS115.
Thanks also to Bruno Bentzen for comments on an earlier version.

\appendix

\newcommand{\apponetitle}{Appendix: Manuscript BMS115 (initial part)}
\section*{\apponetitle}
\addcontentsline{toc}{section}{\apponetitle}


In sections
\ref{L111}~and ~\ref{L117},
I referred to Brouwer's manuscript BMS115.
Here I present the relevant initial part in full;
the remainder 
is about virtual order and about operations in the formation of
well-ordered species.

BMS115
comprises 
two densely written pages
and
is kept 
in folder 222 of Collection 889
at the Noord-Hollands Archief in Haarlem. 
It is accompanied by a helpful
(and calligraphed)
transcription
made by Erik Heijerman  
in probably
1981–1982,
the years he
was assistant to Dirk van Dalen
at Utrecht University.

Brouwer writes these remarks continuously, with \enquote{\(\mid\)} as separator;
I put each in a numbered paragraph instead.

The manuscript seems to have been written
between December 1945\,/\,January 1946
and March 1947.
Indicative of the lower bound is that
in a corner of one page
there is a wholly unrelated remark about
\enquote{\dutch{de zoogenaamd spontane Hetze der studenten tegen Wibaut c.s.}}
(\enquote{the so-called spontaneous Smear Campaign of the students against Wibaut et al.}).
This refers to events in December 1945
about which Wibaut wrote to Brouwer on January 3, 1946.
That letter may or may not have been the first time Brouwer heard about the matter.%
\footnote{See the account in \citet[pp.~731–732]{Dalen2013}, 
and the letters Wibaut to Brouwer,  January 3, 1946 \citep[online supplement, pp.~2247–2248]{Dalen2011},
and Brouwer to Wibaut, January 12, 1946 \citep[online supplement, pp.~2256–2257]{Dalen2011}.}
Suggestive of the upper bound is the circumstance that
the remark in
\S12 
is made in print,
in a generalised form,
at the end 
of 
\enquote{\dutch{Richtlijnen der intuïtionistische wiskunde}}
\citeyearpar{Brouwer1947}
(\enquote{Guidelines of intuitionistic mathematics}),
which was communicated at the meeting of the Academy of March 29, 1947.
Remark \S16 is also closely related to that.

My contentual footnotes have been added to the English translation,
which is my own.


\subsection*{Dutch original}


\selectlanguage{dutch}

\noindent
\underline{Nieuwe invoering}\vspace{\baselineskip}

\noindent
[\S1] 
De vrij doorloopende onbegrensde rij van bouwsels

\noindent
[\S2] 
kan aan allerlei beperkingen worden onderworpen

\noindent
[\S3] 
in het bijz\amend{onder} de \underline{keuze uit} een%
\footnote{[Heijerman: \enquote{aan}]}
enkele tevoren gebouwde fun\-d\amend{a\-men\-taal}\-reeks
\(\mathcal{F}\)
waarin nieten en beëindigingen kunnen voorkomen

\noindent
[\S4] 
hetgeen weer wordt verruimd door \(\mathcal{F}\) te varieeren
en op iedere trap te laten afhangen van de tevoren gedane keuzen (spreiding)

\noindent
[\S5] 
spreiding komt neer op toeordening van een fund\amend{amentaal}reeks
aan de fund\amend{amentaal}reeks
der eindige keuzerijen

\noindent
[\S6] 
spreiding is kennistheoretisch niet essentieel,
maar practisch voorloopig de vruchtbaarste schepping 
uit de kennistheor\amend{etische}
uitbreiding der wiskunde door het intuïtionisme

\noindent
[\S7] 
spreiding der tweede orde blijkt voorlopig niet vruchtbaar en bovendien geen werkelijke 
begripsuitbreiding

\noindent
[\S8] 
al het voorgaande weinig belangrijk, 
daar het er voor de practijk van het intuïtionisme
niet toe doet

\noindent
[\S9] 
het int\amend{uïtionis}\textsuperscript{me}
speelt al een groote rol
vóór invoering van de spreiding
in de wisk\amend{unde} der 1\textsuperscript{e} 
orde

\noindent
[\S10] 
te retracteeren is de eerste zin van
\enquote{\german{Zur Begr\amend{ündung} der I\amend{ntuitionistische} M\amend{athematik} I}}
in Math\amend{ematische} Ann\amend{alen},
want daar schijnt te staan hoewel niet onontkoombaar
dat de spreiding aan de wisk\amend{unde}
ten grondslag ligt,
omdat direct van de reeks der nat\amend{uurlijke} get\amend{allen}
(reeks \(\zeta\))
op de spreiding wordt overgegaan.

\noindent
[\S11] 
De wisk\amend{unde} der 2\textsuperscript{e}
orde
(met de ongebonden oneindig voortloopende reeks en de spreiding als vruchtbare specialiseering)
mag rijpen%
\footnote{[\english{Brouwer wrote \enquote{\dutch{ingrijpen}} and then struck \enquote{\dutch{ing}}}.]}
in een wil\-le\-k\amend{eu\-rig} stadium der wisk\amend{unde}
der
1\textsuperscript{e} 
orde,
hetzij dit stadium het soortbegrip,
en dan tevens het begrip van soort der
n\textsuperscript{de} 
orde,
includeert of niet
(in de oude redactie in 
\german{Math\amend{ematische} Ann\amend{alen}}
is klaarblijkelijk in de vooronderstelde wisk\amend{unde}
der
1\textsuperscript{e} 
orde
het soortbegrip niet geïncludeerd)

\noindent
[\S12] 
het in de oude redactie in
\german{Math\amend{ematische} Ann\amend{alen}}
ten grondslag gelegde 
\enquote{teeken}
179
\enquote{beteekent}
de taalloze constructie van een eenheid,
gevolgd door een zevental,
gevolgd door een negental

\noindent
[\S13] 
in
\enquote{Willen, Weten, Spreken}
is dit laatste geïmpliceerd door de uitdrukkelijke verwijdering van ieder taalteken
uit de wiskunde,
ook al wordt in dat artikel over de spreiding niet gesproken

\noindent
[\S14] 
wat het begin in
\german{Math\amend{ematische} Ann\amend{alen}}
betr\amend{eft},
zou
(gezien mijn onttaling van de
wisk\amend{unde}
in gelijktijdige en vroegere andere geschriften)
kunnen lijken,
alsof ik daar spreek over de wisk\amend{un\-di\-ge} taal en niet over de wiskunde

\noindent
[\S15] 
maar in feite wordt
t\amend{er}
a\amend{angehaalde}
p\amend{laatse}
bedoeld de
\enquote{\french{mathématiques, 2\textsuperscript{nd} cycle}}
en is de
\french{1\textsuperscript{er}}
cycle er voorondersteld.
(eventueel ook met
\enquote{soorten \french{1\textsuperscript{er}} cycle},
die dan iets anders zijn,
dan de 
\enquote{soorten \french{2\textsuperscript{nd}} cycle}) 

\noindent
[\S16] 
letten op het woord 
\enquote{\german{Zeichenfolge}}
op p.~20 
v\amend{an}
h\amend{et}
Duitsche
M\amend{anu}\-S\amend{kript}.


\selectlanguage{english}

\subsection*{English translation}


\noindent
\underline{New introduction}%
\footnote{[\enquote{Introduction} translates 
\enquote{\dutch{invoering}},
which is used for an introduction to a subject,
but not for a (corresponding) preliminary part of a text.]}%
\vspace{\baselineskip}

\noindent
[\S1] 
The freely proceeding unlimited sequence of constructs

\noindent
[\S2] 
may be subjected to various restrictions

\noindent
[\S3] 
especially the
\underline{choice from} 
a priorly constructed fundamental sequence
\(\mathcal{F}\)
in which stops
and sterilisations may occur%
\footnote{[For the terminology, see 
\citet[pp.~14, 15, and 21]{Brouwer1981A}].}

\noindent
[\S4] 
which in turn is enlarged by varying 
\(\mathcal{F}\)
and at each stadium
let it depend on priorly made choices (spread)

\noindent
[\S5] 
a spread amounts to the assignment of a fundamental sequence
to the fundamental sequence of finite choice sequences

\noindent
[\S6] 
epistemologically the spread is not essential,
but practically it is for the time being the most fruitful creation
in the epistemological extension of mathematics by intuitionism

\noindent
[\S7] 
spreads of second order turn out to be fruitless for the time being,
and moreover not a real conceptual extension%
\footnote{[This is yet another notion of order,
which Brouwer had analysed a few years before 
 \citeyearpar{Brouwer1942C}.
In
a spread of first order,
the elements are generated from choice sequences according to a priorly given law.
In a spread of second order,
the elements are generated 
according to an element of a given first-order spread \(M\).
Brouwer showed that
such a spread of second order
can be analysed as a subspecies of a certain first-order spread \(M_1\) derived from \(M\).
Hence no new fundamental notion is called for.]}

\noindent
[\S8] 
all of the preceding of little importance,
as for the practice of intuitionism it makes no difference

\noindent
[\S9] 
int\amend{uitionism}
plays a significant role
already before the introduction of the spread,
in mathematics of the 1st order%
\footnote{[The disambiguating comma here is not in the original,
but,
within this text itself, 
is justified by what is said about the spread in \S11, as well as in \S15.]}

\noindent
[\S10] 
the first sentence of
\enquote{\german{Zur Begr\amend{ündung} der I\amend{ntuitionistische} M\amend{athematik} I}}
in Math\amend{ematische} Ann\amend{alen}%
\footnote{[\citealp{Brouwer1925A}]}
is to be retracted,
as it seems to say,
although not inevitably,
that the spread is at the basis of mathematics,
because it passes directly
from the natural numbers
(the sequence \(\zeta\))
to the spread.

\noindent
[\S11] 
Mathematics of the 2nd 
order
(with the non-lawlike infinitely proceeding sequence and the spread as fruitful specialisation)
may mature
at an arbitrary stadium of the mathematics of the 1st 
order,
whether this stadium includes the notion of species,
and then also the notion of species of the n-th 
order,
or not
(in the old formulation in the 
\german{Math\amend{ematische} Ann\amend{alen}},
evidently
in the presupposed mathematics of the 1st 
order
the notion of species is not included).%
\footnote{[See \S 15 below.]}

\noindent
[\S12] 
The
\enquote{sign} 179
that
in the old wording in
\german{Math\amend{ematische} Ann\amend{alen}}
is at the basis
\enquote{signifies}
the languageless construction of a unity,
followed by seven,
followed by nine.

\noindent
[\S13] 
in
\enquote{\dutch{Willen, Weten, Spreken}}%
\footnote{[\citealp{Brouwer1933A2}]}
this last remark is implied by the explicit removal of every linguistic sign from mathematics,
even though in that article the spread is not discussed

\noindent
[\S14] 
as for the opening in
\german{Math\amend{ematische} Ann\amend{alen}},
it might seem 
(given my delinguistification 
of mathematics in contemporaneous and earlier other writings)
as if I am there speaking of the mathematical language and not of mathematics

\noindent
[\S15] 
but  actually what is meant
at the place cited
is the
\enquote{\french{mathématiques, 2\textsuperscript{nd} cycle}},
and the
\french{1\textsuperscript{er}}
cycle
is presupposed%
\footnote{[Brouwer appears to appropriate these terms
from the significant reforms
of the mathematics education
in the French secondary school system
of the years 1902 and 1905:
\enquote{\french{Les nouveaux programmes distinguent radicalement l'esprit de l'enseignement dans le premier cycle, 
plus expérimental et concret, 
de celui dans le second cycle, plus théorique et abstrait}}
\citep{Belhoste1995}.
Mathematicians who participated in the discussions
around them were for example Poincaré, Hadamard, and Borel;
but I will not attempt here to find out exactly how
Brouwer acquired his knowledge.
For a general historical discussion of these reforms,
see e.g.~\citet{Gispert2013}.]}
(possibly together with 
\enquote{species [of the] \french{1\textsuperscript{er}} cycle},
which in that case are something different than the
\enquote{species [of the] \french{2\textsuperscript{nd}} cycle})%
\footnote{[See the comment in section~\ref{L111}
about what a species of first-order
mathematics could be.]}

\noindent
[\S16] 
pay attention to the word
\enquote{\german{Zeichenfolge}}
on p.~20 
of the
German man\-u\-script.%
\footnote{[I have seen the manuscripts of installments II and III of \enquote{\german{Zur Begründung}}, 
but not of the first.]}

\apptocmd{\thebibliography}{\csname phantomsection\endcsname\addcontentsline{toc}{section}{References}}{}{}

\bibliography{second}

@preamble{ "\newcommand{\SortNoop}[1]{}"
}

@article{Atten2024,
  author =        {{\SortNoop{Atten}}van Atten, Mark},
  journal =       {Philosophia Mathematica},
  number =        {1},
  pages =         {34--81},
  title =         {Intuition, iteration, induction},
  volume =        {32},
  year =          {2024},
}

@article{Bentzen2025,
  author =        {Bentzen, Bruno},
  journal =       {Philosophia Mathematica},
  number =        {1},
  pages =         {69--84},
  title =         {Is iteration an object of intuition?},
  volume =        {33},
  year =          {2025},
}

@book{Stigt1990,
  address =       {Amsterdam},
  author =        {{\SortNoop{Stigt}}van Stigt, Walter},
  publisher =     {North-Holland},
  title =         {Brouwer's Intuitionism},
  year =          {1990},
}

@phdthesis{Brouwer1907,
  author =        {L. E. J. Brouwer},
  note =          {Also Amsterdam and Leipzig: Maas en Van Suchtelen},
  school =        {\dutch{Universiteit van Amsterdam}},
  title =         {\dutch{Over de grondslagen der wiskunde}},
  year =          {1907},
}

@book{Brouwer1912A,
  title = {\dutch{Intuïtionisme en formalisme}},
  author =        {L. E. J. Brouwer},
   year = {1912},
  publisher = {Clausen},
  address = {Amsterdam},
}

@article{Brouwer1929A,
  author =        {L. E. J. Brouwer},
  journal =       {\german{Monatshefte für Mathematik und Physik}},
  pages =         {153–164},
  title =         {\german{Mathematik, Wissenschaft und Sprache}},
  volume =        {36},
  year =          {1929},
}

@incollection{Brouwer1933A2,
  address =       {Groningen},
  author =        {L. E. J. Brouwer},
  crossref =
  {brouwer.clay.hartog.mannoury.pos.revesz.tinbergen.waals1933},
  pages =         {45--63},
  title =         {\dutch{Willen, weten, spreken}},
}

@incollection{Brouwer1949C,
  address =       {Amsterdam},
  author =        {L. E. J. Brouwer},
  booktitle =     {{Proceedings of the 10th International Congress of
                   Philosophy, Amsterdam 1948}},
  editor =        {Evert Beth and Hugo Pos and Jan Hollak},
  pages =         {1235--1249},
  publisher =     {North-Holland},
  title =         {Consciousness, philosophy and mathematics},
  volume =        {2},
  year =          {1949},
}

@book{Brouwer1975,
  address =       {Amsterdam},
  author =        {L. E. J. Brouwer},
  editor =        {Arend Heyting},
  publisher =     {North-Holland},
  title =         {Collected Works. 1: Philosophy and Foundations of
                   Mathematics},
  year =          {1975},
}

@book{Dalen2013,
  address =       {London},
  author =        {{\SortNoop{Dalen}}van Dalen, Dirk},
  publisher =     {Springer},
  title =         {L.\,E.\,J.~Brouwer~– Topologist, Intuitionist,
                   Philosopher},
  year =          {2013},
}

@book{Dalen2011,
  address =       {London},
  author =        {{\SortNoop{Dalen}}van Dalen, Dirk},
  note =          {Online supplement at
                   \protect\url{http://extras.springer.com}.},
  publisher =     {Springer},
  title =         {The Selected Correspondence of {L.\,E.\,J.~Brouwer}},
  year =          {2011},
}

@article{Brouwer1928A2,
  author =        {Brouwer, L. E. J.},
  journal =       {KNAW Proc},
  pages =         {374--379},
  title =         {\german{Intuitionistische Betrachtungen \"{u}ber den
                   Formalismus}},
  volume =        {31},
  year =          {1928},
}

@article{Brouwer1924N,
  author =        {Brouwer, L. E. J.},
  journal =       {Journal für die reine und angewandte Mathematik},
  pages =         {1--7},
  title =         {\german{Über die Bedeutung des Satzes vom
                   ausgeschlossenen Dritten in der Mathematik,
                   insbesondere in der Funktionentheorie}},
  volume =        {154},
  year =          {1924},
}

@article{Brouwer1952B,
  author =        {L. E. J. Brouwer},
  journal =       {South African Journal of Science},
  pages =         {139--146},
  title =         {Historical background, principles and methods of
                   intuitionism},
  volume =        {49},
  year =          {1952},
}

@article{Brouwer1954A,
  author =        {L. E. J. Brouwer},
  journal =       {Canadian Journal of Mathematics},
  pages =         {1--17},
  title =         {Points and spaces},
  volume =        {6},
  year =          {1954},
}

@book{Brouwer1981a,
  address =       {Cambridge},
  author =        {L. E. J. Brouwer},
  editor =        {Dirk van Dalen},
  publisher =     {Cambridge University Press},
  title =         {{Brouwer's Cambridge Lectures on Intuitionism}},
  year =          {1981},
}

@misc{Brouwer.Papers,
  author =        {L. E. J. Brouwer},
  note =          {Collection 889, Noord-Hollands Archief, Haarlem.
\url{https://noord-hollandsarchief.nl/bronnen/archieven?micode=889}},
  title =         {{[Papers]}},
}

@incollection{Pambuccian2020,
  address =       {Cham},
  author =        {Pambuccian, Victor},
  booktitle =     {Handbook of the History and Philosophy of
                   Mathematical Practice},
  editor =        {Sriraman, Bharath},
  pages =         {1--55},
  publisher =     {Springer},
  title =         {Brouwer's intuitionism: mathematics in the being mode
                   of existence},
  year =          {2020},
}

@book{Fraenkel1927,
  address =       {Berlin},
  author =        {Adolf Fraenkel},
  publisher =     {Teubner},
  title =         {\german{Zehn Vorlesungen über die Grundlegung der
                   Mengenlehre}},
  year =          {1927},
}

@article{Brouwer1914,
  author =        {Brouwer, L. E. J.},
  journal =       {\german{Jahresbericht der deutschen
                   Mathematiker-Vereinigung}},
  pages =         {78-83},
  title =         {{[Review of] \german{A.\ Schoenflies und H.\ Hahn.
                   Die Entwickelung der Mengenlehre und ihrer
                   Anwendungen, Leipzig und Berlin 1913}}},
  volume =        {23},
  year =          {1914},
}

@article{Brouwer1918B,
  author =        {L. E. J. Brouwer},
  journal =       {\dutch{KNAW Verhandelingen}},
  pages =         {1–43},
  title =         {\german{Begründung der Mengenlehre unabhängig vom
                   logischen Satz vom ausgeschlossenen Dritten. Erster
                   Teil: Allgemeine Mengenlehre}},
  volume =        {5},
  year =          {1918},
}

@misc{Arnhemsche1947,
  howpublished =  {\emph{Arnhemsche Courant}, February 21, 1947, p.~4},
  key =           {Arnhemsche Courant},
  title =         {\dutch{De wijsbegeerte der wiskunde. Prof.~Brouwer
                   brak met het Aristotelische denken}},
}

@article{Brouwer1925A,
  author =        {L. E. J. Brouwer},
  journal =       {\german{Mathematische Annalen}},
  pages =         {244–257},
  title =         {\german{Zur Begr\"{u}ndung der intuitionistischen
                   Mathematik I}},
  volume =        {93},
  year =          {1925},
}

@book{Atten2007,
  address =       {Dordrecht},
  author =        {{\SortNoop{Atten}}van Atten, Mark},
  publisher =     {Springer},
  title =         {Brouwer Meets Husserl. On the Phenomenology of
                   Choice Sequences},
  year =          {2007},
}

@article{Hilbert1922,
  author =        {David Hilbert},
  journal =       {\german{Abhandlungen aus dem Mathematischen Seminar
                   der Hamburgischen Universität}},
  pages =         {157--177},
  title =         {\german{Neubegr\"{u}ndung der Mathematik (Erste
                   Mitteilung)}},
  volume =        {1},
  year =          {1922},
}

@article{Atten2018,
  author =        {{\SortNoop{Atten}}van Atten, Mark},
  journal =       {Indagationes Mathematicae},
  pages =         {1565--1636},
  title =         {{The Brouwer-Kripke Schema, the Creating Subject, and
                   infinite proofs}},
  volume =        {29},
  year =          {2018},
}

@inproceedings{Sundholm.Atten2008,
  address =       {Basel},
  author =        {Göran Sundholm and Mark {van Atten}},
  booktitle =     {\english{One Hundred Years of Intuitionism
                   (1907--2007). The Cerisy Conference}},
  editor =        {{\SortNoop{Atten}}van Atten, Mark and Pascal Boldini and
                   Michel Bourdeau and Gerhard Heinzmann},
  pages =         {60--77},
  publisher =     {Birkhäuser},
  title =         {The proper interpretation of intuitionistic
                   logic: on Brouwer's demonstration of the Bar
                   Theorem},
  year =          {2008},
}

@article{Heyting1962A,
  author =        {Arend Heyting},
  journal =     {\french{Annales scientifiques de l'Université de Clermont-Ferrand 2}, \textup{Séries Mathématiques}},
  pages =         {101--105},
  publisher =     {\french{{Faculté des Sciences de l'Université de
                   Clermont}}},
  title =         {\french{Méthodes et problèmes de l'intuitionnisme}},
  year =          {1962},
volume = {7},
  note = {(\french{Actes du colloque de mathématiques réuni
                   à Clermont à l'occasion du tricentenaire de la mort
                   de Blaise Pascal. Tome I. Introduction et logique
                   mathématique})},
}

@article{Brouwer1927B,
  author =        {L. E. J. Brouwer},
  journal =       {\german{Mathematische Annalen}},
  pages =         {60--75},
  title =         {\german{{}Über Definitionsbereiche von Funktionen}},
  volume =        {97},
  year =          {1927},
}

@article{Brouwer1947,
  author =        {L. E. J. Brouwer},
  journal =       {Indagationes Mathematicae},
  pages =         {197},
  title =         {\dutch{Richtlijnen der intuïtionistische wiskunde}},
  volume =        {9},
  year =          {1947},
}

@article{Brouwer1942C,
  author =        {Brouwer, L. E. J.},
  journal =       {KNAW Proc},
  pages =         {791--793},
  title =         {\german{Beweis dass der Begriff der Mengen h\"oherer
                   Ordnung nicht als Grundbegriff der intuitionistischen
                   Mathematik in Betracht kommt}},
  volume =        {45},
  year =          {1942},
}

@incollection{Belhoste1995,
  address =       {Paris},
  author =        {Bruno Belhoste},
  booktitle =     {\french{Les sciences dans l'enseignement secondaire
                   français – Textes officiels}},
  editor =        {Bruno Belhoste},
  pages =         {658},
  publisher =     {\french{Institut national de recherche pédagogique}},
  title =         {{[Introduction to text 81: July 27, 1905]}},
  volume =        {1: 1789-1914},
  year =          {1995},
}

@incollection{Gispert2013,
  address =       {},
  author =        {Hélène Gispert},
  booktitle =     {Handbook on the History of Mathematics Education},
  pages =         {229--240},
  publisher =     {Springer},
  title =         {{Mathematics education in France: 1800–1980}},
  year =          {2013},
  editor = {Alexander Karp and Gert Schubring},
}

@book{brouwer.clay.hartog.mannoury.pos.revesz.tinbergen.waals1933,
  address =       {Groningen},
  booktitle =     {\dutch{\textup{L.\,E.\,J.~Brouwer et al.,} De uitdrukkingswijze der wetenschap.
                   Kennistheoretische ppenbare voordrachten gehouden aan
                   de Universiteit van Amsterdam gedurende de kursus
                   1932--1933}},
  author =        {L. E. J. Brouwer and Jacob Clay and Arnold de Hartog and
                   Gerrit Mannoury and Hugo Pos and Géza Révész and
                   Jan Tinbergen and Johannes {van der Waals, Jr}},
  publisher =     {Noordhoff},
  year =          {1933},
}

@ARTICLE{Brouwer1908C,
author={Brouwer, L. E. J.},
journal = {\dutch{Tijdschrift voor Wijsbegeerte}},
pages={152-158},
title={\dutch{De onbetrouwbaarheid der logische principes}},
volume={2},
year={1908}
}

@ARTICLE{Atten.Sundholm2017,
author={{\SortNoop{Atten}}van Atten, Mark and Göran Sundholm},
journal={History and Philosophy of Logic},
title={\english{L.\,E.\,J.~Brouwer \enquote{Unreliability of the logical principles}. A new translation, with an introduction}},
volume={38},
number={1},
pages={24--47},
year={2017}
}

@Misc{Kuiper2004,
  author =       "John Kuiper",
  title =        "{[Transcription of Brouwer's student notebooks 1904–1907]}",
  year =         "2004",
  note =         "{The notebooks are kept in the \citetalias[folder 119]{Brouwer.Papers}.
                 Scans are available at 
\protect\url{https://hdl.handle.net/21.12102/F7DC387ED7824B4F9FA02691C597A84F}, this transcription at
                 \protect\url{http://www.cs.ru.nl/F.Wiedijk/brouwer/index.html}}",
}

@Book{Brouwer1992,
  author =       "L. E. J. Brouwer",
  title =        "\german{Intuitionismus}",
  publisher =    "\german{Bibliographisches Institut,
                 Wissenschaftsverlag}",
  address =      "Mannheim",
  year =         "1992",
  note =         "Edited by D.~van Dalen",
}

@book{Husserl1966,
  title = {\german{Zur Phänomenologie des inneren Zeitbewußtseins (1893--1917)}},
  author = {Husserl, Edmund},
  editor = {Boehm, R.},
  year = 1966,
  series = {Husserliana},
  volume = {X},
  publisher = {Martinus Nijhoff},
  address = {Den Haag},
}

@article{Atten2006b,
  title = {{Two draft letters from Gödel on self-knowledge of reason}},
  author =        {{\SortNoop{Atten}}van Atten, Mark},
  year = 2006,
  journal = {Philosophia Mathematica},
  volume = {14},
  number = {2},
  pages = {255--261}
}

@inproceedings{Tieszen2008,
  title = {{The intersection of intuitionism (Brouwer) and phenomenology (Husserl)}},
  booktitle = {One Hundred Years of Intuitionism (1907--2007). {{The}} Cerisy Conference},
  author = {Tieszen, Richard},
  editor = {van Atten, Mark and Boldini, Pascal. and Bourdeau, Michel and Heinzmann, Gerhard},
  year = 2008,
  pages = {78--95},
  publisher = {Birkhäuser},
  address = {Basel},
}

@article{Beth1947,
 author = {Beth, Evert Willem},
 title = {Semantical considerations on intuitionistic mathematics},
 journal = {Proceedings. Akademie van Wetenschappen Amsterdam},
 volume = {50},
 pages = {1146--1251},
 year = {1947},
}



{

}

\end{document}